\documentclass[11pt,oneside,a4paper]{amsart}

\usepackage[
	a4paper,
	margin=1in
]{geometry}
\usepackage{amsmath,amssymb,amsthm}
\usepackage{mathrsfs}
\usepackage{microtype}
\usepackage{float}
\usepackage{wrapfig}
\usepackage{needspace}
\usepackage{enumitem}
\usepackage{placeins}
\usepackage{graphicx}
\usepackage{aliascnt}
\usepackage[hidelinks]{hyperref}
\usepackage[nameinlink,noabbrev]{cleveref}

\usepackage{comment}
\newtheorem{theorem}{Theorem}[section]
\newtheorem{maintheorem}{Theorem}

\newaliascnt{maincorollary}{maintheorem}

\aliascntresetthe{maincorollary}
\newaliascnt{lemma}{theorem}
\newtheorem{lemma}[lemma]{Lemma}
\aliascntresetthe{lemma}
\newaliascnt{proposition}{theorem}
\newtheorem{proposition}[proposition]{Proposition}
\aliascntresetthe{proposition}
\newaliascnt{corollary}{theorem}
\newtheorem{corollary}[corollary]{Corollary}
\aliascntresetthe{corollary}
\theoremstyle{definition}
\newaliascnt{definition}{theorem}

\aliascntresetthe{definition}
\newaliascnt{example}{theorem}
\newtheorem{example}[example]{Example}
\aliascntresetthe{example}
\newtheoremstyle{boldremark}
{\topsep}{\topsep}
{\normalfont}{}
{\bfseries}{.}
{.5em}{}
\theoremstyle{boldremark}
\newaliascnt{remark}{theorem}
\newtheorem{remark}[remark]{Remark}
\aliascntresetthe{remark}

\makeatletter
\let\c@equation\c@theorem

\let\c@figure\c@theorem

\makeatother
\AtBeginDocument{%
	\makeatletter
	\makeatother
}

\crefformat{equation}{(#2#1#3)}
\Crefformat{equation}{(#2#1#3)}
\crefrangeformat{equation}{(#3#1#4)--(#5#2#6)}
\Crefrangeformat{equation}{(#3#1#4)--(#5#2#6)}
\crefmultiformat{equation}{(#2#1#3)}{ and (#2#1#3)}
{, (#2#1#3)}{, and (#2#1#3)}
\Crefmultiformat{equation}{(#2#1#3)}{ and (#2#1#3)}
{, (#2#1#3)}{, and (#2#1#3)}

\crefname{theorem}{theorem}{theorems}
\Crefname{theorem}{Theorem}{Theorems}
\crefname{maintheorem}{Theorem}{Theorems}
\Crefname{maintheorem}{Theorem}{Theorems}
\crefname{maincorollary}{corollary}{corollaries}
\Crefname{maincorollary}{Corollary}{Corollaries}
\crefname{lemma}{lemma}{lemmas}
\Crefname{lemma}{Lemma}{Lemmas}
\crefname{proposition}{proposition}{propositions}
\Crefname{proposition}{Proposition}{Propositions}
\crefname{corollary}{corollary}{corollaries}
\Crefname{corollary}{Corollary}{Corollaries}
\crefname{definition}{definition}{definitions}
\Crefname{definition}{Definition}{Definitions}
\crefname{example}{example}{examples}
\Crefname{example}{Example}{Examples}
\crefname{remark}{remark}{remarks}
\Crefname{remark}{Remark}{Remarks}

\newcommand{\stackstag}[1]{\href{https://stacks.math.columbia.edu/tag/#1}{Tag~#1}}

\newcommand{\cO}{\mathcal O}
\newcommand{\Spec}{\operatorname{Spec}}
\newcommand{\Sing}{\operatorname{Sing}}
\newcommand{\Reg}{\operatorname{Reg}}
\newcommand{\Red}{\operatorname{Red}}
\newcommand{\divi}{\operatorname{div}}

\newcommand{\Deltaast}{\Delta^{\!*}}
\newcommand{\Xast}{X^{\!*}}

\begin{document}

	\title{Topological Fibrations and Connectivity of Nearby Analytic Fibers}

	\author{Pablo Portilla Cuadrado}
	\address{Universidad Polit\'ecnica de Madrid, Madrid, Spain}
	\email{p.portilla@upm.es}

	\author{Antoni Rangachev}
	\address{Institute of Mathematics and Informatics, Bulgarian Academy of Sciences, and Institut de Math\'ematiques de Jussieu-Paris Rive Gauche, Paris, France}
	\email{rangachev@imj-prg.fr}


	\begin{abstract}
	
		We study the embedded topology and the connectedness of the nearby 
		fibers of a morphism of complex analytic germs over a base of 
		arbitrary dimension. For a sufficiently small representative we show 
		that there exists a finite partition of the base into real 
		subanalytic strata such that over each stratum the embedded fibers in 
		a fixed ball form a locally trivial topological fibration. As a 
		corollary we obtain that the Milnor fibers of the pullbacks of the 
		morphism along the arcs in the base have finitely many embedded 
		topological types, and that the monodromy on their cohomology has 
		finitely many Jordan normal forms. If the base is irreducible, the 
		total space and the fibers are of pure dimension, and the special 
		fiber has isolated singularities, then we show that the embedded 
		fibers form a locally trivial topological fibration over a connected 
		Zariski-open dense subset of the base. Suppose the base is reduced 
		and irreducible, and the total space and the fibers are of pure 
		dimension. We prove that each nearby fiber is connected and the 
		generic fibers are irreducible provided the total space is 
		irreducible and the special fiber is generically reduced along each 
		of its irreducible components. For reducible total spaces we prove 
		that each nearby fiber is connected under a criterion on the reduced 
		intersection graph of the family. We prove the same for families 
		whose special fiber is reduced with an isolated singularity. For 
		families over a curve these results are due to Bobadilla, Greuel and 
		Hamm. We give examples which show that the hypotheses on the special 
		fiber cannot be dropped.
	
	\end{abstract}

	\maketitle

	\section{Introduction}\label{sec:intro}

	A basic problem in singularity theory is to understand how the fibers of
	a morphism $f:X\to Y$ of complex analytic spaces vary. We view $f$ as a
	\emph{family}, $X$ as the \emph{total space} of the family, and $Y$ as its
	\emph{parameter space} or \emph{base}. We ask under what conditions on
	$X$ and $Y$ the fibers of $f$ are well-behaved. More precisely, in this
	work we address two questions. First, when do the \emph{generic fibers}
	of $f$, i.e.\ the fibers over a Zariski-open dense subset of $Y$, form a
	locally trivial topological fibration? Second, when is each fiber of $f$
	close enough to a given fiber connected? Both questions are local on the
	base. So throughout we work with germs $f:(X,x)\to(Y,0)$ and with
	sufficiently small representatives.

	For families over a curve the answers are classical. By L\^e's fibration
	theorem \cite{Le1977} the fibers over a punctured disc form a locally
	trivial topological fibration, and the theorem of Bobadilla, Greuel and
	Hamm (see \cite[Section~8]{Greuel2017}) gives a criterion for the
	connectedness of the nearby fiber in terms of the reduced points of the
	special fiber. Much less is known when the base is of dimension at least
	two, and extending these results presents two difficulties. First, the
	fibers of a fixed representative need not form a topological fibration
	over any nonempty Zariski-open subset of the base, even if the family is
	flat and all of its fibers are reduced. Second, the existence of a reduced
	point on the special fiber, which is enough over a curve when the total
	space is irreducible, no longer guarantees that the nearby fibers are
	connected. In this work we address both difficulties, and we obtain the
	corresponding results over a complex analytic base of arbitrary dimension.

	\subsection*{The fibration theorem}
	Let's fix some notation. For a complex analytic space $Z$ denote by $|Z|$
	its underlying topological space and by $Z_{\mathrm{red}}$ its reduction.
	Let $f:(X,x)\to(Y,0)$ be a morphism of complex analytic germs. Fix a
	relative embedding $X\subset\mathbb C^N\times Y$. Denote by $\mathbb
	B_\epsilon$ the open ball of radius $\epsilon$ in $\mathbb C^N$ centered at
	the origin, and set $\mathbb S_\epsilon:=\partial\mathbb B_\epsilon$. For a
	representative $T$ of $(Y,0)$ and a point $t\in T$ denote by $X_t$ the fiber
	of $f$ over $t$. Our goal is to control the topology of the fibers in a
	fixed ball together with their embedding in the ball. In
	\Cref{thm:finite-embedded-types} and \Cref{prop:curve-topological-fibration}
	we prove the following.

	\begin{maintheorem}\label{thm:A}
		Let $f:(X,x)\to(Y,0)$ be a morphism of complex analytic germs with a
		relative embedding $X\subset\mathbb C^N\times Y$. The following holds.
		\begin{enumerate}[label=\textup{(\roman*)}]
			\item Let $\mathbb B_\epsilon$ be a sufficiently small ball and let $T$
			be a relatively compact representative of $(Y,0)$ such that $X$ is
			defined near $\overline{\mathbb B}_\epsilon\times\overline T$. Then, after
			$T$ is replaced by a smaller representative, there exists a finite
			partition of $|T|$ into connected real analytic, subanalytic strata
			such that over each stratum the triples
			\[
			\bigl(\overline{\mathbb B}_\epsilon,\ |X_t|\cap\overline{\mathbb B}_\epsilon,\ \mathbb S_\epsilon\bigr)
			\]
			form a locally trivial topological fibration.
			\item Assume $(Y,0)$ is irreducible of dimension $k\ge1$, $|X|$ is of
			pure dimension $k+d$ with $d\ge1$, each nonempty fiber of $f$ has
			support of pure dimension $d$, and the special fiber $X_0$ is smooth
			off a finite set. Then the ball and the representative can be chosen
			so that these triples form a locally trivial topological fibration
			over a connected dense complex Zariski-open subset $U$ of
			$T_{\mathrm{red}}$.
		\end{enumerate}
	\end{maintheorem}

	Part~\textup{(i)} follows from Teissier's theorem on compatible subanalytic
	stratifications \cite[Th\'eor\`eme~1.2]{Teissier1989} and the first isotopy
	lemma \cite[Proposition~11.1 and Corollary~10.3]{Mather2012}. In
	\Cref{thm:finite-embedded-types} we prove a stronger statement, in which the
	trivializations preserve, in addition to the fiber and the boundary sphere,
	finitely many prescribed linear subspaces of $\mathbb C^N$, or a linear
	subspace that varies in a Grassmannian. In \Cref{cor:varying-radius-types}
	we let the radius of the ball vary, too. We show that the fibers have
	finitely many embedded topological types for all sufficiently small
	positive radii and all parameters in a fixed representative of the base.
	In particular, the Milnor fibers of the pullbacks of $f$ along the
	nonconstant convergent arcs in the base have finitely many embedded
	topological types. Combining this fact with the classical monodromy theorem we get that,
	as we vary the arc and the cohomological degree, only finitely many
	Jordan normal forms occur for the action of the monodromy on the
	complex cohomology of these Milnor fibers (see \Cref{cor:arc-monodromy}).
	Moreover, there exists a positive integer $M$, depending only on
	$f$, such that the $M$th power of each of these monodromy operators
	is unipotent.

	Part~\textup{(ii)} is a consequence of a more general criterion, which we
	prove in \Cref{thm:finite-embedded-types}. Suppose the base and the
	dimensions are as in \textup{(ii)}. Suppose that, after passage to the
	reduced base, the morphism is smooth off a reduced closed analytic subset
	which is finite over the base and is contained in a smaller ball, and that
	the fibers of this smooth restriction are transverse to the boundary sphere.
	Then the conclusion of \textup{(ii)} holds, and the trivializations preserve
	each local sheet of the finite map from this analytic subset to the base.
	In \Cref{prop:curve-topological-fibration} we show that the criterion
	applies under the hypothesis of \textup{(ii)} on the special fiber, and
	that each nearby fiber is generically reduced in the chosen ball. For
	families of curves it is enough to assume that the special fiber is
	generically reduced along each of its irreducible components. In both
	parts of \Cref{thm:A} the trivializations restrict to local
	trivializations of the embedded fibers in the open ball.

	For semiuniversal deformations of isolated singularities Greuel sketches a
	related stratification argument, which he credits to Hamm \cite[proof of
	Lemma~2.13 in the arXiv version]{Greuel2020}. Here the result applies to
	each morphism that satisfies the hypotheses above, and it gives explicit
	control of the boundary of the fixed ball.

	The strata in \textup{(i)} are real subanalytic, whereas the set $U$ in
	\textup{(ii)} is the complement of a proper closed complex analytic subset
	of the base. This distinction is essential. In
	\Cref{ex:no-generic-fibration} we give a flat family over a smooth base of
	dimension two, with smooth total space and reduced fibers of dimension two,
	such that no bounded representative of the source admits a topological
	fibration over a nonempty complex Zariski-open subset of the base. Thus in
	\textup{(ii)} the hypothesis on the special fiber cannot be replaced by the
	assumption that the fibers are reduced.

	\subsection*{Connectedness of nearby fibers}
	Next we consider the problem of the connectedness of each fiber close
	enough to the special one. Suppose first that the base is a smooth curve.
	Let $f:(X,x)\to(\mathbb C,0)$ be a morphism of complex analytic germs with
	$X$ reduced. Denote by $X_0$ the special fiber of $f$ with its
	scheme-theoretic structure, and by $\Red(X_0)$ the open subset of $X_0$
	that consists of the points at which $X_0$ is reduced. Assume no
	irreducible component of $X$ is contained in $X_0$. Note that the
	components contained in $X_0$ do not meet the nearby fibers, but they
	cannot be simply discarded, because removing them may change the
	reducedness of $X_0$ (see \Cref{rem:active-part-warning}). The theorem of Bobadilla, Greuel and Hamm
	\cite[Theorem~8.2]{Greuel2017} states that the Milnor fiber of $f$ is
	irreducible if $X$ is irreducible and $\Red(X_0)\ne\varnothing$.
	Furthermore, if $X=X^1\cup\dots\cup X^r$ is reducible, then the Milnor
	fiber of $f$ is connected provided the graph $G(f)$ is connected. Here the
	vertices of $G(f)$ are $X^1,\dots,X^r$, and $X^i$ and $X^j$ are joined by
	an edge if $X^i\cap X^j\cap\Red(X_0)\neq\varnothing$.

	We state this result in the form above as \Cref{thm:BGH}, and we give a
	proof of it. Greuel's proof combines a monodromy argument due to Bobadilla
	with an intersection lemma due to Greuel. Suppose $X$ is irreducible.
	Following Hamm's approach through weak Stein factorization
	\cite{Hamm2020} we express the same cyclic obstruction as follows. We show
	that if the general fiber of the normalization of $X$ has $r$ connected
	components, then the pullback of $f$ to the normalization is the $r$th
	power of a holomorphic function. So $r$ divides the multiplicity of each
	irreducible component of the special fiber of the normalization
	(\Cref{prop:multiplicity}). Suppose $X$ is reducible.
	Then we use Greuel's intersection lemma as well, but we replace the
	induction on the number of components by an argument that considers each
	partition of the set of components of the whole family. In this way we
	avoid a gap in the step of the induction in which a component is removed.
	Indeed, removing a component can change the reducedness of the special
	fiber, and so it can disconnect the reduced intersection graph of the
	remaining family. See \Cref{rem:BGH-proof-comparison} for the precise
	comparison.

	Suppose next that the base is of arbitrary dimension. Let
	$f:(X,x)\to(Y,0)$ be a morphism of complex analytic germs. Assume $(Y,0)$
	is reduced and irreducible of dimension $k\ge1$, $X$ is reduced of pure
	dimension $k+q$ with $q\ge1$, and each nonempty fiber of $f$ is of pure
	dimension $q$. Let $X=X^1\cup\dots\cup X^r$ be the decomposition of $X$
	into irreducible components. Define the \emph{reduced intersection graph}
	$G_0(f)$ as the graph with vertices $1,\dots,r$ in which $i\ne j$ are
	joined by an edge if $X^i\cap X^j\cap\Red(X_0)\neq\varnothing$ as germs at
	$x$. The main result of this paper is the following.

	\begin{maintheorem}\label{thm:B}
		Let $f:(X,x)\to(Y,0)$ be as above. Assume that one of the following
		conditions holds.
		\begin{enumerate}[label=\textup{(\arabic*)}]
			\item $X$ is irreducible, and the scheme-theoretic special fiber $X_0$
			is generically reduced along each of its irreducible components.
			\item $G_0(f)$ is connected, and for each $i$ the special fiber
			$(X^i)_0$ of the irreducible component $X^i$ is generically reduced
			along each of its irreducible components.
			\item $f$ is a family of reduced isolated singularities, i.e.\ $X_0$ is
			reduced and smooth off $x$.
		\end{enumerate}
		Then for a sufficiently small representative $f:X\to T$ the fiber $X_t$
		is connected for each $t\in T$. Moreover, in case \textup{(1)} there
		exists a connected dense complex Zariski-open subset $U$ of $T$ such that
		the fiber $X_t$ is irreducible for each $t\in U$.
	\end{maintheorem}

	Case \textup{(1)} is \Cref{thm:analytic-higher-irreducible}, case 
	\textup{(2)} is \Cref{thm:CM-version}, and case \textup{(3)} is 
	\Cref{cor:isolated-family}. A first application of \Cref{thm:B} is given 
	in \cite{BengusGaffneyRangachev2026}. There case \textup{(3)} is used for 
	flat families of reduced curves in the proof of the Zariski upper 
	semicontinuity of the Milnor number (see 
	\cite[Theorem~6.7]{BengusGaffneyRangachev2026}).

	Let's sketch the proof of \Cref{thm:B}. Consider \textup{(1)}. Suppose 
	first that the base is normal. Using
	Flenner's local Bertini theorem \cite{Flenner1977} we cut the source by
	general hyperplanes, and we normalize after each cut, until the relative
	dimension becomes one. Because the resulting family of curves is locally a
	product along the smooth part of its special fiber, the branches of the
	special curve label all connected components of the general fibers. Then we
	cut the base down to a curve, and by Grothendieck's connectedness theorem
	we get that all these labels belong to a single component. Because the
	total space of the family of curves is normal, its general fibers are
	smooth, and hence they are irreducible. Suppose next that the base is
	reduced and irreducible. If we normalize the source only, then the special
	fiber may fail to remain generically reduced. So we normalize the source
	and the base simultaneously, which preserves the hypotheses. The
	normalization of the base may have several points over a nearby parameter.
	But a local section of $f$ lifts to the normalizations. So the images of
	the corresponding fibers upstairs are connected and they have a point in
	common, which gives connectedness downstairs. Note that if the original
	total space is normal and the special fiber has a smooth point, then the
	base is normal, because $f$ is locally a product at that point.

	Consider \textup{(2)}. By \textup{(1)} the fibers of each irreducible
	component of $X$ are connected. Let $X=X_A\cup X_B$ be a partition of the
	set of components of $X$ into two nonempty unions. Because $G_0(f)$ is
	connected, $X_A$ and $X_B$ have a point in common at which $X_0$ is
	reduced. Applying Greuel's intersection lemma to the reduced base change
	of $f$ along a curve in the base we get that the fibers of $X_A$ and $X_B$
	meet over each point of this curve close enough to $0$. Then by the curve
	selection lemma for subanalytic sets we get that they meet over each
	parameter close enough to $0$. Here it is the special fiber of the whole
	family that is required to be reduced at the chosen point, not the special
	fibers of $X_A$ and $X_B$. Note that the curves lie in a reduced
	irreducible base which is not assumed to be normal.

	Consider \textup{(3)}. By \Cref{thm:A} the fibers in a fixed ball form a
	locally trivial fibration over a connected dense complex Zariski-open
	subset $U$ of the base, and by \Cref{thm:finite-embedded-types} there
	exists a nonconstant holomorphic map from a disc to the base that maps
	the punctured disc to $U$. The base change of $f$ along this map is a
	family over a disc with the same special fiber. Because $f$ is locally a
	product at the smooth points of the reduced special fiber, this family has
	no irreducible component contained in its special fiber. So the
	one-parameter theorem applies to it. Because the fibers are transverse to
	the boundary of the fixed ball, the connectedness of the Milnor fiber of
	this family gives the connectedness of the fibers over $U$ in the fixed
	ball.

	In \textup{(1)}, for the families of curves, and in \textup{(3)} these
	arguments give connected fibers over the dense subset $U$ of the base
	only. To pass to each parameter we prove
	\Cref{lem:connected-specialization}. The representative in a closed ball
	is proper, each fiber is smooth off a finite set, and each fiber is
	transverse to the boundary sphere, which gives collars. So a separation of
	a fiber persists on the nearby fibers, which contradicts the connectedness
	of the fibers over $U$. Furthermore, in \textup{(1)} we use finite relative
	projections to ensure that the curves obtained by the hyperplane cuts meet
	each connected component of each fiber of the original family. In
	\textup{(2)} the argument is direct. If a nearby fiber is disconnected,
	then the connected fibers of the irreducible components of $X$ split into
	two groups whose unions are disjoint, which is impossible as we just saw.
	Note that in \textup{(1)} irreducibility is obtained for the generic
	fibers only, and this cannot be improved (see
	\Cref{ex:reducible-locus}).

	The hypothesis in \textup{(1)} is stronger than the one in the
	one-parameter theorem. There it is enough that the special fiber has a
	reduced point, whereas here the special fiber is required to be
	generically reduced along each of its irreducible components. In
	\Cref{ex:mixed-special-fiber} we show that this cannot be avoided. We give
	a flat family over $\mathbb C^2$ with smooth irreducible total space whose
	special fiber has two irreducible components of multiplicity one and a
	third one of multiplicity four. The nearby fibers of this family are
	disconnected for each parameter in a nonempty open subset of the base in
	the Euclidean topology, and such a subset meets each nonempty complex
	Zariski-open subset of the base. Thus over a base of dimension at least
	two it is not enough to assume that the special fiber is generically
	reduced along some of its irreducible components.

		\subsection*{Organization of the paper}
	In \Cref{sec:fibration} we prove the finiteness of the embedded
	topological types of the fibers and the criterion for local triviality
	over a complex Zariski-open subset of the base
	(\Cref{thm:finite-embedded-types}). We derive \Cref{thm:A} from them, and
	we give the example which shows that the hypothesis on the special fiber
	in \Cref{thm:A} cannot be dropped. We apply the finiteness to the Milnor
	fibers of the pullbacks of $f$ along the arcs in the base
	(\Cref{cor:varying-radius-types}) and to the Jordan normal forms of their
	monodromy (\Cref{cor:arc-monodromy}). In \Cref{sec:analytic-connectivity} we
	prove \Cref{thm:B}. In \Cref{subsec:analytic-one-param} we treat the
	irreducible case of the one-parameter theorem. In \Cref{subsec:flenner} we
	recall Flenner's local Bertini theorem. In
	\Cref{subsec:analytic-higher-irreducible} we prove case \textup{(1)} of
	\Cref{thm:B} using hyperplane sections of the source, specialization of
	connectedness, families of curves and simultaneous normalization. In
	\Cref{rem:smooth-pencil} we give a direct proof of the generic
	irreducibility over a smooth base of dimension two. In
	\Cref{subsec:reducible-one-param} we treat the reducible case of the
	one-parameter theorem. In \Cref{subsec:curve-radius} we prove case
	\textup{(3)}, and in \Cref{subsec:reduced-intersection-connectivity} we
	prove case \textup{(2)} by showing that intersections persist across each
	partition of the set of components of the whole family.
	\Cref{ex:mixed-special-fiber,ex:disappearing-pairwise-intersection} show
	that the hypothesis of generic reducedness is needed, and that in the
	partition argument one has to work with the special fiber of the whole
	family.
    
	\subsection*{Acknowledgments}
	The outline and most of the proofs were worked out during the meeting ``Topology and Geometry of Curves'' of the two authors with Norbert A'Campo, which took place in Anette and Norbert A'Campo's house in Basel, Switzerland, from July 17 to July 24, 2026. The authors would like to thank Norbert A'Campo and Bernard Teissier for stimulating and helpful discussions.  The first author was supported by RYC2022-035158-I, funded by MCIN/AEI/10.13039/501100011033 and by the FSE+.  The second author was supported by the Swiss National Science Foundation grant no.~228841, ``Topological, Metric, and Algebraic Equisingularity Theory'', under the program PROMYS and by the Ministry of Education and Science of Bulgaria.

\subsection*{AI Disclosure}
The pursuit of the two main results of this paper was motivated by problems the authors encountered in their joint work on the Milnor fibers of curve singularities. The authors formulated both results and conceived the ideas underlying their proofs. AI tools (Claude Fable 5.2 and ChatGPT Astra 6.2) assisted in working out technical details, constructing some of the examples in the paper, proofreading the manuscript, improving its exposition, and conducting bibliographic searches.

\section{Finite fiber types and a fibration theorem}\label{sec:fibration}
	In this section we are going to prove \Cref{thm:A}. We start by
	showing that, once we fix a small enough representative of a morphism
	of complex analytic germs, only finitely many embedded topological
	types of fibers appear. In the second part of the following theorem
	we give sufficient conditions to have a locally trivial fibration
	over a connected complex Zariski-open subset of the base. We see in
	\Cref{prop:curve-topological-fibration} how to check these conditions
	when the special fiber has at most isolated singularities. The case
	of curves is the one that we use in \Cref{sec:analytic-connectivity}.
	
	Let us first fix some notation. Given a complex analytic space $Z$,
	we denote by $|Z|$ its underlying topological space and by
	$Z_{\mathrm{red}}$ its reduction. Given a morphism $f:X\to T$ and a
	point $t\in T$, we consider the fiber $X_t$ with its analytic
	structure, that is, with the structure defined by the ideal generated
	by the pullbacks of the germs of holomorphic functions on $T$ vanishing
	at $t$. Whenever we consider a relative embedding
	$X\subset\mathbb C^N\times T$ sending $x$ to $(0,0)$, we use the notation
	\(
	\mathbb B_\epsilon=\{u\in\mathbb C^N:\lVert u\rVert<\epsilon\},
	\) and \(
	\mathbb S_\epsilon=\partial\mathbb B_\epsilon.
	\)
	
	\begin{theorem}\label{thm:finite-embedded-types}
		Let $f:(X,x)\to(Y,0)$ be a morphism of complex analytic germs and
		let $X\subset\mathbb C^N\times Y$ be a relative embedding. Take a
		small ball $\mathbb B_\epsilon$ and a relatively compact representative
		$T$ of $(Y,0)$ such that $X$ is defined on a neighborhood of
		$\overline{\mathbb B}_\epsilon\times\overline T$. Let
		\[
		X^\epsilon=|X|\cap(\overline{\mathbb B}_\epsilon\times T),
		\qquad F_t=|X_t|\cap\overline{\mathbb B}_\epsilon\quad(t\in T).
		\]
		\begin{enumerate}[label=\textup{(\roman*)}]
			\item\label{finite-types-real} After possibly shrinking $T$, given
			any finite collection of complex linear subspaces
			$L_1,\ldots,L_s\subset\mathbb C^N$ (possibly $s=0$), there exists a
			finite partition of $|T|$ into connected real analytic, subanalytic
			strata such that, over each of them, the tuples
			\[
			\bigl(\overline{\mathbb B}_\epsilon,F_t,
			L_1\cap\overline{\mathbb B}_\epsilon,\ldots,
			L_s\cap\overline{\mathbb B}_\epsilon,\mathbb S_\epsilon\bigr)
			\]
			form a locally trivial topological fibration.
			
			Moreover, given an integer $0\le r\le N$, let
			$G_r=\operatorname{Gr}_{\mathbb C}(r,N)$ denote the Grassmannian of
			$r$-dimensional complex linear subspaces of $\mathbb C^N$. There
			exists a finite partition of $|T|\times G_r$ into connected real
			analytic, subanalytic strata such that, over each of them, the tuples
			\[
			\bigl(\overline{\mathbb B}_\epsilon,F_t,L\cap\overline{\mathbb B}_\epsilon,\mathbb S_\epsilon\bigr),
			\qquad (t,L)\in|T|\times G_r,
			\]
			form a locally trivial topological fibration.
			
			\item\label{finite-types-complex} Suppose that $(Y,0)$ is irreducible
			of dimension $k\ge1$ and that $|X|$ is of pure dimension $k+d$,
			with $d\ge1$. Consider the morphism
			$f':X'=X\times_T T_{\mathrm{red}}\to T_{\mathrm{red}}$ induced by
			$f$. Suppose that, in a neighborhood of $X^\epsilon$ in $X'$, there
			exists a reduced closed analytic subset $S$ finite over
			$T_{\mathrm{red}}$. Let $R=X'\setminus S$ and,
			for $t\in T$, let $R_t=R\cap X'_t$. Assume that $f'|_R$ is smooth and that for
			some $0<\epsilon_0<\epsilon$ we have
			\begin{equation}\label{eq:generic-boundary-criterion}
				S\subset \mathbb B_{\epsilon_0}\times T_{\mathrm{red}},
				\qquad R_t\pitchfork\mathbb S_\epsilon\quad(t\in T).
			\end{equation}
			Then, after possibly shrinking $T$, there exists a proper closed
			complex analytic subset $\Delta\subsetneq T_{\mathrm{red}}$
			containing $\Sing(T_{\mathrm{red}})$ such that
			$U=T_{\mathrm{red}}\setminus\Delta$ is connected and $S|_U\to U$ is
			a finite local biholomorphism. The projection
			\[
			\bigl(\overline{\mathbb B}_\epsilon\times U,\ X^\epsilon|_U,\ S|_U,\ \mathbb S_\epsilon\times U\bigr)\longrightarrow U
			\]
			is a locally trivial topological fibration and the trivializations
			can be taken to preserve each of the local sheets of $S|_U\to U$.
			Moreover, there exists a nonconstant holomorphic map
			$\gamma:(D,0)\to(T_{\mathrm{red}},0)$ from a disc such that
			$\gamma(D\setminus\{0\})\subset U$.
		\end{enumerate}
	\end{theorem}
	
	\begin{proof}
		We start by proving \textup{(i)} in the case $s=0$. Consider an
		embedding of a representative of $Y$ in $\mathbb C^M$ and take an
		open ball $\mathbb B\subset\mathbb C^M$ centered at $0$. Let
		$T=Y\cap\mathbb B$ and $K=|Y|\cap\overline{\mathbb B}$. We take
		$\mathbb B$ small enough so that $K$ is compact and $X$ is defined
		on a neighborhood of $\overline{\mathbb B}_\epsilon\times K$.
		Consider the following three sets
		\[
		C=\overline{\mathbb B}_\epsilon\times K,
		\qquad A=|X|\cap C,
		\qquad H=\mathbb S_\epsilon\times K.
		\]
		Let $\pi:C\to K$ be the projection given by $\pi(u,t)=t$. Observe
		that $C$, $A$, $H$ and $\pi^{-1}(K\setminus|T|)$ are compact
		subanalytic sets. In particular the restriction of $\pi$ to each
		of them is proper. We can therefore apply Teissier's theorem
		\cite[Th\'eor\`eme~1.2]{Teissier1989} to $\pi$ asking that each
		of these sets be a union of strata.
		
		In this way we get Whitney stratifications $C=\bigsqcup_\alpha C_\alpha$
		and $K=\bigsqcup_\beta K_\beta$ by connected real analytic,
		subanalytic strata such that each $\pi|_{C_\alpha}$ is a surjective
		submersion onto some $K_{\beta(\alpha)}$. The reason for including
		$\pi^{-1}(K\setminus|T|)$ is that, since $\pi$ is surjective, we
		get that $K\setminus|T|$ and hence also $|T|$ are unions of strata.
		We denote by $T_j$ the strata contained in $|T|$. There are finitely
		many of them since the stratification of $K$ is locally finite and
		$K$ is compact.
		
		Fix one of the $T_j$ and let $t_0\in T_j$. We have that
		$C_j=\overline{\mathbb B}_\epsilon\times T_j$ is closed in
		$\mathbb C^N\times T_j$ and that $\pi|_{C_j}$ is proper
		and restricts to a submersion on each stratum. Hence, by the first isotopy lemma
		\cite[Proposition~11.1 and Corollary~10.3 in the original 1970 notes]{Mather2012},
		there exists a neighborhood $V$ of $t_0$ in $T_j$ and a
		homeomorphism over $V$
		\[
		\bigl(\overline{\mathbb B}_\epsilon,F_{t_0},\mathbb S_\epsilon\bigr)\times V
		\cong
		\bigl(\overline{\mathbb B}_\epsilon\times V,X^\epsilon|_V,
		\mathbb S_\epsilon\times V\bigr).
		\]
		Since $T_j$ is connected, any two fibers over points of $T_j$ have
		the same embedded topological type.
		
		Suppose now that we are given $L_1,\ldots,L_s$. In order to get
		trivializations which preserve also the intersections of the ball
		with these subspaces, it is enough to add the compact subanalytic sets
		$P_a=(L_a\cap\overline{\mathbb B}_\epsilon)\times K$, $1\le a\le s$,
		to the list of sets that we asked to be unions of strata.
		
		Let us see how to proceed when we allow the linear subspace to vary.
		Fix $0\le r\le N$ and associate to each $L\in G_r$ the Hermitian
		orthogonal projection $P_L$ onto $L$. In this way we can see $G_r$
		as the compact real algebraic set given by the equations
		$P_L^*=P_L$, $P_L^2=P_L$ and $\operatorname{tr}P_L=r$, where $*$
		denotes conjugate transpose. Now $u\in L$ precisely when $P_Lu=u$.
		Hence the set
		\[
		E_r=\{(u,t,L)\in C\times G_r:P_Lu=u\}
		\]
		is compact and subanalytic. We repeat the previous argument with
		the projection $C\times G_r\to K\times G_r$ given by
		$(u,t,L)\mapsto(t,L)$. This time we ask that $C\times G_r$,
		$A\times G_r$, $E_r$, $H\times G_r$ and the inverse image of
		$(K\setminus|T|)\times G_r$ be unions of strata. Again all these
		sets are compact, so the corresponding projections are proper.
		Since $K\times G_r$ is compact, we get a finite partition of
		$|T|\times G_r$ as before. Observe that the fibers of $A\times G_r$,
		$E_r$ and $H\times G_r$ over $(t,L)$ are precisely $F_t$,
		$L\cap\overline{\mathbb B}_\epsilon$ and $\mathbb S_\epsilon$,
		respectively. Hence the first isotopy lemma gives the desired
		trivializations.
		
		We turn now our attention to \textup{(ii)}. For simplicity, let
		us still denote by $f:X\to T$ the morphism $f':X'\to T_{\mathrm{red}}$.
		Observe that we keep the same embedded sets and the same fibers. Since $(Y,0)$ is irreducible, we can
		take $T$ small enough so that $T_{\mathrm{reg}}$ is connected.
		Let $q=f|_S$ and $R=X\setminus S$. By the finiteness of $q$ we
		can also assume that $S$ has finitely many irreducible components.
		
		We first want to find an open subset of $T_{\mathrm{reg}}$ over
		which $S$ is locally a disjoint union of images of sections. For this, let
		$\Delta_0$ be the union of $\Sing T$ and the image by $q$ of the
		points of $S$ at which $q$ is not a local biholomorphism. Since $q$
		is finite, these are precisely the points at which $q$ is not smooth.
		They form a closed complex analytic subset of $S$
		\cite[Corollary~I.1.116]{GreuelLossenShustin2007} and their image is
		closed complex analytic in $T$ \cite[Corollary~I.1.68]{GreuelLossenShustin2007}.
		
		Let us see that $\Delta_0\subsetneq T$. Take an irreducible
		component of $S$ mapping onto $T$. It has dimension $k$ and the
		smooth points of $S$ mapping to $T_{\mathrm{reg}}$ form a dense
		open subset of this component. At a general point of this open
		subset we have that $dq$ has rank $k$. Indeed, if the maximal rank
		on some open set were smaller than $k$, by the holomorphic rank
		theorem we would find fibers of positive dimension, contradicting
		the finiteness of $q$. Hence by the inverse function theorem $q$ is
		a local biholomorphism on a dense open subset of the component. On
		the other hand, the components which do not map onto $T$ have images
		of dimension smaller than $k$. Therefore $\dim\Delta_0<k$.
		
		We want Whitney's conditions to be satisfied along
		each of the sections. For this we use that $X_{\mathrm{red}}$ is of
		pure dimension. By \cite[Chapter~VI, Section~2, Proposition~2.1]{Teissier1982},
		for each irreducible component $S_\alpha$ of $S$ mapping onto $T$
		there exists a proper closed complex analytic subset
		$B_\alpha\subsetneq S_\alpha$ such that the pair
		$\bigl((X_{\mathrm{red}})_{\mathrm{reg}}\setminus S_\alpha,
		(S_\alpha)_{\mathrm{reg}}\setminus B_\alpha\bigr)$ satisfies
		Whitney's conditions. Let
		\[
		\Delta=\Delta_0\cup\bigcup_{q(S_\alpha)=T}q(B_\alpha),
		\qquad U=T\setminus\Delta.
		\]
		Again by the finiteness of $q$, $\Delta$ is closed complex analytic
		and, since $\dim B_\alpha<k$ for each $\alpha$ in the union, we
		have that $\dim\Delta<k$. Observe that $U$ is smooth and connected
		since we have removed from the connected complex manifold
		$T_{\mathrm{reg}}$ a proper closed complex analytic subset.
		
		Take $t_0\in U$. By construction the restriction $q|_{S|_U}$ is a
		finite local biholomorphism. Hence we can take a connected coordinate
		neighborhood $V\subset U$ of $t_0$ small enough so that
		$q^{-1}(V)=S_1\sqcup\cdots\sqcup S_m$ with
		$q|_{S_i}:S_i\xrightarrow{\;\sim\;}V$ (possibly $m=0$). These are
		the local sheets of $q$ to which we refer in the statement. Since
		$R|_V$ is smooth and open in $(X_{\mathrm{red}})_{\mathrm{reg}}$,
		by our choice of $\Delta$ each pair $(R|_V,S_i)$ satisfies Whitney's
		conditions.
		
		In order to apply the first isotopy lemma we have to take into
		account also the boundary of the ball. Let $M=\mathbb C^N\times V$,
		$C_\epsilon=\overline{\mathbb B}_\epsilon\times V$ and
		$H=\mathbb S_\epsilon\times V$. We denote by $\pi:M\to V$ the
		projection and by $h:M\to\mathbb R$ the function given by
		$h(u,t)=\lVert u\rVert^2$. In what follows we consider real tangent
		spaces. We partition $C_\epsilon$ into the following sets (we leave
		out the ones that are empty)
		\[
		\begin{array}{ll}
			A^\circ=(\mathbb B_\epsilon\times V)\setminus|X|,
			& A^\partial=H\setminus|X|,\\
			R^\circ=R\cap(\mathbb B_\epsilon\times V),
			& R^\partial=R\cap H,
		\end{array}
		\qquad S_1,\ldots,S_m.
		\]
		Observe that $A^\circ$, $A^\partial$ and $R^\circ$ are open subsets
		of $M$, $H$ and $R|_V$, respectively. Also, by the transversality
		condition in \eqref{eq:generic-boundary-criterion}, $R^\partial$ is
		a smooth hypersurface of $R|_V$.
		
		Let us check Whitney's conditions. Given two distinct pieces $P$
		and $Q$, take sequences of points $x_\nu\in P$ and $y_\nu\in Q$
		converging to the same point $y\in Q$. Suppose that
		$T_{x_\nu}P\to\tau$ and that $\mathbb R(x_\nu-y_\nu)\to\ell$ in
		the ambient real coordinates. We have to see that \textup{(a)}
		$T_yQ\subset\tau$ and \textup{(b)} $\ell\subset\tau$.
		\begin{enumerate}[label=\textup{(\roman*)}]
			\item If $P=A^\circ$, we have that $T_{x_\nu}P=T_{x_\nu}M$ and
			therefore $\tau=T_yM$. In this case both conditions are satisfied
			independently of which of the sets $A^\partial$, $R^\circ$,
			$R^\partial$ or $S_i$ we are considering as $Q$.
			
			\item Suppose now that $(P,Q)=(A^\partial,R^\partial)$. Since
			$A^\partial$ is open in $H$, we have that
			$T_{x_\nu}A^\partial=T_{x_\nu}H\to T_yH=\tau$ and
			$T_yR^\partial\subset T_yH$. On the other hand, both sequences
			are contained in the same smooth manifold $H$. Hence the limit
			of the secant lines is also contained in $T_yH$.
			
			\item For $(P,Q)=(R^\circ,R^\partial)$ we can argue in the
			same way. Indeed, recall that $R$ is smooth in a neighborhood
			of $y$ on both sides of $H$. Since $dh_y|_{T_yR}\ne0$, we can
			take $h-\epsilon^2$ as one of the real coordinates on $R$ around
			$y$. In these coordinates $R^\circ=\{h-\epsilon^2<0\}$ and
			$R^\partial=\{h-\epsilon^2=0\}$. In particular,
			$T_{x_\nu}R^\circ=T_{x_\nu}R\to T_yR=\tau$ and
			$T_yR^\partial=T_yR\cap\ker dh_y\subset\tau$. Again, since both
			sequences are contained in $R$, we get that $\ell\subset T_yR$.
			
			\item Finally, for the pairs $(R^\circ,S_i)$ we have already
			checked both conditions when choosing $\Delta$.
		\end{enumerate}
		Observe that these are all the possibilities since $|X|\cap C_\epsilon$
		and $H$ are closed in $C_\epsilon$ and the $S_i$ are disjoint and
		closed over $V$. In particular, we cannot have a sequence of points
		of $S_i$ converging to a point of $H$ since
		$\overline{S_i}^{\,C_\epsilon}\subset\overline{\mathbb B}_{\epsilon_0}\times V$
		and $\epsilon_0<\epsilon$.
		
		We take as strata the connected components of the previous sets.
		Since these sets are semianalytic, their connected components form
		a locally finite partition of $C_\epsilon$ \cite[p.~1581]{Lojasiewicz1993}.
		Whitney's conditions are still satisfied and the frontier condition
		follows from \cite[Corollary~10.5]{Mather2012}. In this way we have
		found a Whitney stratification of $C_\epsilon$ for which
		$X^\epsilon|_V$, each $S_i$ and $H$ are unions of strata.
		
		Let us see now that $\pi$ is a submersion when restricted to each
		of these strata. For $A^\circ$ and $A^\partial$ this follows from
		the fact that they are open in $\mathbb C^N\times V$ and
		$\mathbb S_\epsilon\times V$, respectively. For $R^\circ$ it follows
		from the smoothness of $f$ on $R$ and on each $S_i$ the restriction
		of $\pi$ is actually a biholomorphism onto $V$.
		
		It remains to check what happens on $R^\partial$. Take $p\in R^\partial$
		and let $t=f(p)$. We have
		\[
		K_p=\ker(df_p:T_pR\to T_tV)=T_pR_t,
		\qquad T_pR^\partial=T_pR\cap\ker dh_p.
		\]
		By \eqref{eq:generic-boundary-criterion} we can find $v\in K_p$
		such that $dh_p(v)\ne0$. Given $w\in T_tV$, take $\xi\in T_pR$
		such that $df_p(\xi)=w$. We want to find a vector with the same
		image by $df_p$ which is tangent to $R^\partial$. For this it is
		enough to take
		\[
		\xi^\partial=\xi-\frac{dh_p(\xi)}{dh_p(v)}v.
		\]
		Indeed, $dh_p(\xi^\partial)=0$ and, since $v\in K_p$, we still
		have that $df_p(\xi^\partial)=w$. That is, we have the exact sequence
		\[
		0\longrightarrow K_p\cap\ker dh_p
		\longrightarrow T_pR^\partial
		\xrightarrow{\;df_p\;}T_tV\longrightarrow0.
		\]
		Hence $\pi$ is a submersion on each of the strata.
		
		Finally, $\pi|_{C_\epsilon}$ is proper since the inverse image of
		any compact subset $Q\subset V$ is
		$\overline{\mathbb B}_\epsilon\times Q$, which is compact. We are
		now in a position to apply the first isotopy lemma
		\cite[Proposition~11.1 and Corollary~10.3]{Mather2012}. By taking
		$V$ smaller if necessary, we get a homeomorphism
		\[
		\Phi:\overline{\mathbb B}_\epsilon\times V\xrightarrow{\;\sim\;}C_\epsilon,
		\qquad \Phi(u,t)=(\phi_t(u),t),
		\]
		which preserves the strata and satisfies
		$\pi\circ\Phi=\operatorname{pr}_V$. We can assume that
		$\phi_{t_0}=\operatorname{id}_{\overline{\mathbb B}_\epsilon}$.
		Denote by $p_i$ the point of $\overline{\mathbb B}_\epsilon$ such
		that $S_i\cap\pi^{-1}(t_0)=\{(p_i,t_0)\}$. By our choice of the
		stratification we have that
		\[
		\begin{aligned}
			\Phi(F_{t_0}\times V)&=X^\epsilon|_V,\\
			\Phi(\{p_i\}\times V)&=S_i\quad(1\le i\le m),\\
			\Phi(\mathbb S_\epsilon\times V)&=H.
		\end{aligned}
		\]
		Observe that we have obtained a trivialization which keeps track of
		each of the sheets separately. Also, since $\phi_t$ takes
		$\mathbb S_\epsilon$ to itself, it takes $\mathbb B_\epsilon$ to
		itself and $\phi_t(F_{t_0}\cap\mathbb B_\epsilon)=|X_t|\cap\mathbb B_\epsilon$.
		Hence, by restricting $\Phi$, we can identify
		$f:|X|\cap(\mathbb B_\epsilon\times V)\to V$ with the projection
		$\operatorname{pr}_V:(F_{t_0}\cap\mathbb B_\epsilon)\times V\to V$.
		
		We are left with finding the holomorphic map $\gamma$ of the
		statement. Suppose first that $k\ge2$ and take $k-1$ hyperplanes
		$H_1,\ldots,H_{k-1}$ through $0$ in an ambient space of $T$ in
		such a way that
		\[
		\dim(T\cap H_1\cap\cdots\cap H_{k-1},0)=1,
		\]
		and their intersection with $\Delta$ is zero-dimensional or empty.
		For this, at each step we take a hyperplane which does not contain
		any of the finitely many positive-dimensional irreducible components
		of the previous intersections with $T$ and with $\Delta$. Let
		$(\Gamma,0)$ be any irreducible component of the curve thus obtained
		in $T$. If $k=1$ we simply take $\Gamma=T$. In either case, for a
		small enough representative we have that $\Gamma\setminus\{0\}\subset U$.
		Since the normalization of $(\Gamma,0)$ is a smooth curve germ, by
		parametrizing $\Gamma$ we get the desired nonconstant holomorphic
		map $\gamma:(D,0)\to(T,0)$.
	\end{proof}
	
	We are going to apply the first part of the previous theorem, with
	a small modification, to the study of Milnor fibers. By a
	\emph{convergent arc} in $(Y,0)$ we mean a germ of holomorphic map
	$\gamma:(\mathbb C,0)\to(Y,0)$. We only use the set of these arcs
	as an index set, so we do not need to put any topology on it.
	
	\begin{corollary}[Finiteness of embedded Milnor fiber types]\label{cor:varying-radius-types}
		Let $f:(X,x)\to(Y,0)$ be a morphism of complex analytic germs and
		fix a relative embedding $(X,x)\subset(\mathbb C^N\times Y,(0,0))$.
		Given a nonconstant convergent arc $\gamma$ in $(Y,0)$, let $F$ be
		a closed Milnor fiber of the pullback of $f$ along $\gamma$ and
		let $\overline{\mathbb B}$ be the intersection of the chosen
		Milnor ball with the corresponding parameter hyperplane. Then, as
		we vary $\gamma$, we get only finitely many pairs
		$(\overline{\mathbb B},F)$ up to homeomorphism.
	\end{corollary}
	
	Let us make precise which ball we are considering in the previous
	statement. The relative embedding of $X$ induces an embedding of the
	pullback in $\mathbb C^N_u\times\mathbb C_s$. If $\epsilon_\gamma$
	is the radius of a Milnor ball for the pullback and $s\ne0$ is small
	enough, the ball of the statement is
	\[
	\overline{\mathbb B}_{\gamma,s}
	=\overline{\mathbb B}^{N+1}_{\epsilon_\gamma}
	\cap(\mathbb C^N\times\{s\})
	=\{(u,s):\lVert u\rVert^2\le\epsilon_\gamma^2-|s|^2\}.
	\]
	Here we take the boundary of this ball in $\mathbb C^N\times\{s\}$.
	Observe that any homeomorphism between two such pairs takes the
	boundary of one ball to the boundary of the other. Hence we get the
	same finiteness result for the open embedded fibers. We allow the
	Milnor fiber to be empty.
	
	Recall also that, given an embedding $(X,x)\subset(\mathbb C^N,0)$,
	by taking the graph of $f$ we get a relative embedding in
	$\mathbb C^N\times Y$.
	
	\begin{proof}
		The point is that the radius of the Milnor ball that we take for
		one arc might be too big for another one. In order to take this
		into account we do the same as in the proof of
		\Cref{thm:finite-embedded-types}\textup{(i)}, considering also the
		radius as a parameter.
		
		As before, we embed the base in $\mathbb C^M$ and take an open ball
		$\mathbb B$ centered at $0$. Let $T=Y\cap\mathbb B$ and
		$K=|Y|\cap\overline{\mathbb B}$. We take $\epsilon>0$ and $\mathbb B$
		small enough so that $X$ is defined on a neighborhood of
		$\overline{\mathbb B}_\epsilon\times K$. This time we consider the sets
		\[
		\begin{aligned}
			C&=\{(u,t,r)\in\mathbb C^N\times K\times[0,\epsilon]:
			\lVert u\rVert^2\le r^2\},\\
			A&=\{(u,t,r)\in C:(u,t)\in|X|\},\\
			H&=\{(u,t,r)\in C:\lVert u\rVert^2=r^2\}.
		\end{aligned}
		\]
		Observe that these three sets are compact and subanalytic and that
		the projection
		\[
		\pi:C\longrightarrow K\times[0,\epsilon],
		\qquad (u,t,r)\longmapsto(t,r),
		\]
		is proper and surjective. We apply again
		\cite[Th\'eor\`eme~1.2]{Teissier1989} asking that $C$, $A$, $H$ and
		the two sets
		\[
		\pi^{-1}\bigl((K\setminus|T|)\times[0,\epsilon]\bigr),
		\qquad \pi^{-1}(K\times\{0\})
		\]
		be unions of strata. All these sets are compact so the restrictions
		of $\pi$ to them are proper. As in the previous proof, we get that
		$|T|\times(0,\epsilon]$ is a union of connected strata. Observe
		that, although we are only interested in positive radii, by including
		$r=0$ we have a locally finite stratification of the compact set
		$K\times[0,\epsilon]$ and hence only finitely many strata.
		
		Let $Q$ be one of the strata contained in $|T|\times(0,\epsilon]$.
		Again $\pi^{-1}(Q)$ is closed in $\mathbb C^N\times Q$ and the
		map $\pi|_{\pi^{-1}(Q)}$ is proper and restricts to a submersion
		on each stratum. By the first isotopy lemma
		\cite[Proposition~11.1 and Corollary~10.3 in the original 1970
		notes]{Mather2012} we get local trivializations preserving $A$ and
		$H$. That is, over each such $Q$ we have a locally trivial
		fibration of triples
		\[
		\bigl(\overline{\mathbb B}_r,
		|X_t|\cap\overline{\mathbb B}_r,\mathbb S_r\bigr),
		\qquad (t,r)\in|T|\times(0,\epsilon].
		\]
		Since each $Q$ is connected and there are only finitely many of
		them, we get only finitely many triples up to homeomorphism. Also, since the trivializations preserve $H$,
		we can restrict them to the complements of the boundary spheres.
		
		Let us see now where the Milnor fibers appear among these triples.
		Take a nonconstant convergent arc $\gamma:(\mathbb C,0)\to(Y,0)$
		and consider the reduction of the pullback of $f$ along $\gamma$
		in $\mathbb C^N_u\times\mathbb C_s$. Take a Milnor ball of radius
		$\epsilon_\gamma\le\epsilon$ small enough for this germ
		\cite[Theorem~1.1]{Le1977}. For $s\ne0$ small enough we have that
		$|s|<\epsilon_\gamma$ and $\gamma(s)\in T$. Denote by
		$\mathbb S_{\gamma,s}$ the boundary of $\overline{\mathbb B}_{\gamma,s}$
		in $\mathbb C^N\times\{s\}$. The closed Milnor fiber is given by
		\[
		F_{\gamma,s}=\{(u,s):(u,\gamma(s))\in|X|,
		\lVert u\rVert^2+|s|^2\le\epsilon_\gamma^2\}.
		\]
		Now, by projecting onto the first factor we identify isometrically
		$\overline{\mathbb B}_{\gamma,s}$ with $\overline{\mathbb B}_r$,
		where $r=(\epsilon_\gamma^2-|s|^2)^{1/2}\in(0,\epsilon]$. By this
		identification $F_{\gamma,s}$ corresponds to
		$|X_{\gamma(s)}|\cap\overline{\mathbb B}_r$ and $\mathbb S_{\gamma,s}$
		to $\mathbb S_r$. That is, we get precisely the triple corresponding
		to $(\gamma(s),r)$. This proves the corollary since, even if both
		$\epsilon_\gamma$ and the disc on which we take $s$ depend on $\gamma$,
		we always have that $(\gamma(s),r)\in|T|\times(0,\epsilon]$.
	\end{proof}
	
	\begin{remark}[Comparison with Valette's triviality theorem]\label{rem:valette-radius}
		Observe that in \Cref{cor:varying-radius-types} we fix the morphism
		$f$ and we vary the arc. Let us see what happens if we only fix the
		special fiber. Consider for instance the complex Whitney umbrella
		$W=\{u^2+v^2w=0\}\subset\mathbb C^3$. For each integer $n\ge4$ we
		have the following deformation of $W$
		\[
		p_n:\bigl(\{u^2+v^2w+t w^{n-1}=0\},0\bigr)
		\longrightarrow(\mathbb C,0),
		\qquad (u,v,w,t)\longmapsto t.
		\]
		Since $t$ is a nonzerodivisor in the local ring of the hypersurface,
		$p_n$ is flat. Each fiber over $t\ne0$ has only one singular point
		and the singularity at this point is of type $D_n$. Recall that
		we can see this singularity as the quotient $\mathbb C^2/G_n$,
		where $G_n$ is the binary dihedral group of order $4(n-2)$
		\cite[Section~1.1]{Reid2002}. By averaging a Hermitian form over
		$G_n$ we can assume that $G_n\subset\operatorname{SU}(2)$. Since the only
		element of $\operatorname{SU}(2)$ having $1$ as an eigenvalue is
		the identity, $G_n$ acts freely on $\mathbb S^3$. Hence the link
		of the singularity is $\mathbb S^3/G_n$ and its fundamental group
		is $G_n$. So, by varying $n$, we get pairwise
		nonhomeomorphic Milnor fibers since the local fundamental groups at
		their only nonmanifold points have different orders.
		
		Let us go back to the proof of \Cref{cor:varying-radius-types}.
		Since the sets $C$, $A$ and $H$ that we considered there are compact
		and subanalytic, they are globally subanalytic. Hence we can apply
		Valette's theorem \cite[Theorem~2.2 and Remark~2.3(a)]{Valette2005}
		to all three sets at the same time, taking $(t,r)$ as parameter.
		In this way we get a finite globally subanalytic partition and,
		over each of its pieces, ambient trivializations which are
		bi-Lipschitz on each fiber and preserve the ball, its intersection
		with $|X_t|$ and the boundary sphere. So in the case of the previous corollary
		we actually get a stronger result since there are only finitely
		many embedded bi-Lipschitz types of Milnor fibers, even keeping
		track of the boundary spheres. The bi-Lipschitz constants might
		depend on $(t,r)$ \cite[Remark~2.3(b)]{Valette2005}.
		
		Observe that in both arguments we can take a different Milnor
		radius for each arc. Also, for a fixed radius we get by the same
		reasoning that there are only finitely many bi-Lipschitz types of
		the tuples of \Cref{thm:finite-embedded-types}\textup{(i)}. For this
		it is enough to include the prescribed linear subspaces among the
		sets to be preserved or, if we let the subspace vary, to consider
		the incidence relation over the Grassmannian, which is definable.
		
		What do we gain then by proving \Cref{thm:A}\textup{(ii)}?
		Several of the pieces of a finite real subanalytic partition might
		have nonempty interior. Any dense open subset of the base has to
		intersect all these pieces and nothing assures us that we have local
		triviality when passing from one piece to another. Under the hypotheses of
		\Cref{thm:A}\textup{(ii)} we get a locally trivial topological
		fibration of triples, for a fixed ball, over a single connected dense
		complex Zariski-open subset $U$ of the base. It is precisely this
		fact that we use in the proof of \Cref{cor:isolated-family}. We take
		a holomorphic map $\gamma:(D,0)\to(T_{\mathrm{red}},0)$ such that
		$\gamma(D\setminus\{0\})\subset U$.
		Once we know that the fibers in the fixed ball along the punctured
		disc are connected, by local triviality and the connectedness of $U$
		we get that all the fibers over $U$ are connected.
	\end{remark}
	
	\begin{remark}
		Let us insist on the fact that the partition of
		\Cref{thm:finite-embedded-types}\textup{(i)} is real subanalytic
		and depends on the representative. For instance, a stratum in
		$\mathbb C$ might be a real interval and hence need not contain any
		complex analytic curve. It is the disc of part~\textup{(ii)}
		that allows us to reduce the problem to the case of one parameter. By pulling back
		along $\gamma$ we get a morphism over a disc whose fibers over points
		different from $0$ have the same embedded topological type as the
		fibers over $U$. As we will see in \Cref{ex:no-generic-fibration},
		some extra hypotheses are needed to get such a fibration over a
		complex Zariski-open subset of the base.
		
		For morphisms between reduced complex analytic spaces, Sabbah
		obtains, after modifying the base, complex analytic stratifications
		satisfying Thom's condition. In the nonproper case, near a compact
		subset of a fiber, he considers a finite collection of morphisms,
		each of them a composition of local blow-ups
		\cite[Th\'eor\`emes~1 and~2]{Sabbah1983}.
	\end{remark}
	
	\begin{remark}
		As we have seen, the first part of \Cref{thm:finite-embedded-types}
		is a consequence of Teissier's result on subanalytic stratifications
		\cite[Th\'eor\`eme~1.2]{Teissier1989} and the first isotopy lemma
		\cite[Proposition~11.1]{Mather2012}. In order to keep track of the
		boundary and of the linear subspaces we only have to ask that each
		of them, inside the ball, be a union of strata. We refer to
		\Cref{rem:valette-radius} for the stronger result that one obtains
		using Valette's theorem.
		
		For the second part we use generic Whitney regularity
		\cite[Chapter~VI, Section~2, Proposition~2.1]{Teissier1982} together
		with the finiteness of $S\to T$ and the transversality of the fibers
		to the sphere. In the case of a semiuniversal deformation of an
		isolated singularity, Greuel sketches a proof, which he attributes
		to Hamm, of the finiteness of the topological types of Milnor fibers
		\cite[proof of Lemma~2.13 in the arXiv version]{Greuel2020}. There
		one also uses that the critical locus is finite over the base and
		that the fibers are transverse to the boundary. For a related
		criterion by Hironaka involving Thom's condition we refer to
		\cite[Corollaire~1.3.2]{Sabbah1983}.
		
		Parusi\'nski and P\u{a}unescu prove simultaneous ambient triviality for
		finite collections of analytic germs along the zero section, locally
		on the parameter space and outside a proper analytic subset
		\cite[Definition~6.1 and Theorem~6.2 in the author manuscript]{ParusinskiPaunescu2017}.  Their
		trivializations are defined on neighborhoods of the section that may
		depend on the parameter.  Part~\textup{(ii)} gives trivializations on a
		fixed closed ball, preserving its boundary and each local sheet of
		$S$.  \Cref{prop:curve-topological-fibration} verifies its hypotheses
		from conditions on the special fiber.
	\end{remark}
	
	In the following corollary, when we say that an analytic space is
	of pure dimension we refer to the dimensions of the irreducible
	components of its reduction. On the other hand, in order to determine
	the relative nonsmooth locus, that is, the set of points at which
	the morphism is not smooth, we have to take into account the analytic
	structures of both spaces.
	
	\begin{corollary}[Generic embedded fibration for families with isolated singularities]\label{prop:curve-topological-fibration}
		Let $f:(X,x)\to(Y,0)$ be a morphism of complex analytic germs with
		$(Y,0)$ irreducible of dimension $k\ge1$. Suppose that $|X|$ is of
		pure dimension $k+d$ and that the support of each nonempty fiber
		is of pure dimension $d$, with $d\ge1$. Suppose also that, for a
		small enough representative, the special fiber $X_0$ is smooth
		outside a finite set.
		
		Then, given a relative embedding in $\mathbb C^N\times Y$, we can
		find a sufficiently small connected representative $T$ of $(Y,0)$,
		radii $0<\epsilon_0<\epsilon$ and an embedded representative of $X$
		defined on a neighborhood of $\overline{\mathbb B}_\epsilon\times T$
		satisfying the following properties. Let $S$ denote the relative
		nonsmooth locus of $f':X'=X\times_T T_{\mathrm{red}}\to T_{\mathrm{red}}$
		in $\mathbb B_\epsilon\times T_{\mathrm{red}}$, considered with its
		reduced structure. Then $S$ is finite over $T_{\mathrm{red}}$ and is
		contained in $\mathbb B_{\epsilon_0}\times T_{\mathrm{red}}$. Each
		fiber is smooth along $\mathbb S_\epsilon$ and transverse to it.
		Moreover, $X'\cap(\mathbb B_\epsilon\times T_{\mathrm{red}})$ and
		each of the fibers $X_t\cap\mathbb B_\epsilon$ are generically reduced.
		
		There exists a proper closed complex analytic subset
		$\Delta\subsetneq T_{\mathrm{red}}$ containing
		$\Sing(T_{\mathrm{red}})$ such that $U=T_{\mathrm{red}}\setminus\Delta$
		is connected, $S|_U\to U$ is a finite local biholomorphism (possibly
		$S|_U=\varnothing$) and the projection
		\[
		\bigl(\overline{\mathbb B}_\epsilon\times U,\,
		|X|\cap(\overline{\mathbb B}_\epsilon\times U),\,S|_U,\,
		\mathbb S_\epsilon\times U\bigr)\longrightarrow U
		\]
		is a locally trivial topological fibration. We can take the
		trivializations so that they preserve each of the local sheets of
		$S|_U\to U$ and, by restricting them to the open ball, we get a
		locally trivial embedded fibration.
	\end{corollary}
	
	\begin{proof}
		Observe first that $X'_t\cong X_t$ as analytic spaces since the
		map $\{t\}\to Y$ factors through $Y_{\mathrm{red}}$. Also the
		underlying embedded space is the same. As before we denote by
		$f:X\to T$ the morphism obtained by this change of base, keeping
		on $X$ the induced analytic structure. We take $T$ reduced,
		irreducible and small enough.
		
		Let us see first that $f$ is smooth at any smooth point $p=(u_p,0)$
		of the special fiber. The image of the ideal of $X\subset\mathbb C^N\times T$
		in $\cO_{\mathbb C^N,u_p}$ is the ideal of $X_0$. Since $X_0$ is
		smooth of dimension $d$ at $p$, we can take $N-d$ generators of
		this last ideal with linearly independent differentials
		\cite[Proposition~I.1.48]{GreuelLossenShustin2007}. We lift these
		generators to local equations of $X$ and, after embedding $T$ locally
		in $\mathbb C^M$, we extend the equations to $\mathbb C^N\times\mathbb C^M$.
		Observe that their differentials with respect to the first $N$
		variables are still linearly independent at $p$. Hence, by applying
		the implicit function theorem \cite[Theorem~I.1.18]{GreuelLossenShustin2007}
		and restricting to $T$, we find that the germ defined by these
		equations in $\mathbb C^N\times T$ is isomorphic over $(T,0)$ to
		$(T,0)\times(\mathbb C^d,0)$.
		
		Now $(X,p)$ is a closed subgerm of this product. It is here that
		we use that $|X|$ is of pure dimension $k+d$. Indeed, since the
		product is irreducible and of the same dimension as $(X,p)$, the
		two germs have the same support. And since the product is reduced,
		the ideal defining $(X,p)$ in it is zero. That is, around $p$ the
		morphism $f$ is, up to isomorphism, the projection onto the first
		factor of the previous product.
		
		Denote by $\Sigma$ the relative nonsmooth locus of $f$ with its
		reduced structure. This is a closed analytic subset of $X$
		\cite[Corollary~I.1.116]{GreuelLossenShustin2007} and, by what we
		have just proved, $\Sigma\cap X_0$ is finite. Observe also that,
		since $T$ is reduced and a smooth morphism is locally a product
		projection with a complex manifold, $X$ is reduced outside $\Sigma$.
		
		We are going to see that we can take the same sphere for all the
		fibers. For this, take a representative of $X$ in $\mathbb C^N\times T$
		defined on a neighborhood of $\overline{\mathbb B}_r\times T$ for
		some $r>0$. Let $R=X\setminus\Sigma$ and let $h:\mathbb C^N\to\mathbb R$
		be given by $h(u)=\lVert u\rVert^2$. Take $0<\epsilon<r$ such that
		$\epsilon^2$ is a regular value of $h|_{R_0}$ and $\mathbb S_\epsilon$
		does not intersect $\Sigma\cap X_0$. Since $\Sigma\cap X_0$ is finite,
		we can take $0<\epsilon_0<\epsilon$ such that all the points of
		$\Sigma\cap X_0$ in $\overline{\mathbb B}_\epsilon$ are contained
		in $\mathbb B_{\epsilon_0}$. We claim that, by taking $T$ smaller
		if necessary, we have
		\begin{equation}\label{eq:curve-uniform-boundary}
			\Sigma\cap(\overline{\mathbb B}_\epsilon\times T)
			\subset \mathbb B_{\epsilon_0}\times T,
			\qquad R_t\pitchfork\mathbb S_\epsilon\quad(t\in T).
		\end{equation}
		Indeed, take a relatively compact neighborhood of $0$ in $T$ and
		consider the product of the closed annulus
		$\overline{\mathbb B}_\epsilon\setminus\mathbb B_{\epsilon_0}$ with
		the closure of this neighborhood. The intersection of $\Sigma$ with
		this product is compact and its image by $f$ does not contain $0$.
		Hence by shrinking $T$ we get the first assertion.
		
		In particular, all the points of $X$ on $\mathbb S_\epsilon\times T$
		belong to $R$. At such a point of the fiber over $t$ we lose
		transversality precisely when the differential of $h|_{R_t}$ vanishes.
		Since $f|_R$ is locally a product projection, the tangent spaces to
		the fibers vary continuously, even over the singular points of $T$.
		Hence the set of points at which we lose transversality is closed
		in $X\cap(\mathbb S_\epsilon\times T)$. By our choice of $\epsilon$
		there are no such points in the special fiber. By the same compactness
		argument as before we get the second assertion of
		\eqref{eq:curve-uniform-boundary}.
		
		Let $S=\Sigma\cap(\mathbb B_\epsilon\times T)$ with its reduced
		structure. Observe that by the first inclusion in
		\eqref{eq:curve-uniform-boundary} we get the same set if we take
		the closed ball. In particular $q=f|_S:S\to T$ is proper. Let us
		see that, after possibly shrinking $T$ once more, $q$ is finite.
		Since $S_0$ is finite, by \cite[Theorem~I.1.66]{GreuelLossenShustin2007}
		we can take a neighborhood of each of its points on which $q$ has
		finite fibers. The complement in $S$ of the union of these neighborhoods
		is closed and, since $q$ is proper, so is its image. This image does
		not contain $0$. Hence, by taking $T$ small enough, each fiber of
		$q$ is contained in the union of the previous neighborhoods and is
		therefore finite. In the case in which $S_0$ is empty we simply
		take $T$ small enough so that $S$ is empty.
		
		Now each fiber in the ball is smooth outside the finite set $S_t$.
		Since every irreducible component of a nonempty fiber has dimension
		$d\ge1$, we find that the fiber is generically reduced along each
		of its components. On the other hand, $\dim S\le k<k+d$ and hence
		$S$ cannot contain any irreducible component of
		$X\cap(\mathbb B_\epsilon\times T)$. We have already seen that $X$
		is reduced outside $\Sigma$. Putting these two facts together we
		get that $X\cap(\mathbb B_\epsilon\times T)$ is generically reduced.
		Recall that here $X$ denotes the space obtained after making the
		change of base to $T_{\mathrm{red}}$.
		
		Finally, let $X^\epsilon=|X|\cap(\overline{\mathbb B}_\epsilon\times T)$.
		By \eqref{eq:curve-uniform-boundary} the closed set
		$\Sigma\cap\{\lVert u\rVert\ge\epsilon\}$ does not intersect
		$X^\epsilon$. By removing this set we get a neighborhood of
		$X^\epsilon$ in which $\Sigma=S$. In particular $S$ is closed
		analytic in this neighborhood and $f$ is smooth outside $S$.
		This together with the finiteness of $q$ and
		\eqref{eq:curve-uniform-boundary} allows us to apply
		\Cref{thm:finite-embedded-types}\textup{(ii)}. We get in this way
		the desired $\Delta$ and the trivializations preserving the boundary
		and each of the local sheets of $S$. This finishes the proof of the
		corollary and hence of \Cref{thm:A}.
	\end{proof}
	
	\paragraph{Curve case.}
	
	Suppose now that $d=1$ and that the special fiber is generically
	reduced along each of its irreducible components. Its nonreduced
	locus is closed analytic \cite[Proposition~I.1.93]{GreuelLossenShustin2007}
	and does not contain any of these components. The same happens with
	the singular locus of its reduction
	\cite[Corollary~I.1.111]{GreuelLossenShustin2007}. Since we are
	dealing with curves, by taking a small enough representative we
	get that the union of the two sets is finite. Outside this union
	the special fiber is smooth. Hence, under the remaining hypotheses
	on the base and the dimensions, we can apply
	\Cref{prop:curve-topological-fibration}. It is in this form that
	we use the corollary in \Cref{sec:analytic-connectivity}.
	
	\begin{example}\label{ex:no-generic-fibration}
		One might ask if, assuming that $f$ is flat and has reduced fibers,
		we can do without the hypothesis on the special fiber in
		\Cref{prop:curve-topological-fibration}. We are going to see that this
		is not the case even when both spaces are smooth.
		
		For any $k\ge2$ let $\lambda\in\mathbb C^{k-2}$ and consider the
		morphism
		\[
		g:(\mathbb C^{k+2}_{s,x,u,v,\lambda},0)\longrightarrow
		(\mathbb C^k_{s,t,\lambda},0),\qquad
		g(s,x,u,v,\lambda)=(s,uv-sx,\lambda).
		\]
		In the case $k=2$ we simply omit $\lambda$ and all the conditions
		on it. Observe that, for $s\ne0$, we can solve for $x$ in the
		equation $uv-sx=t$ and hence the fiber is a smooth surface. On the
		other hand, for $s=0$ we get the equation $uv=t$ which defines a
		smooth surface if $t\ne0$ and the reduced union of two planes if
		$t=0$. In particular all the fibers are reduced and of pure dimension
		two. Since the local rings of the total space are Cohen--Macaulay,
		the base is smooth and the dimension of each fiber is the difference
		of the dimensions of the two spaces, we get by miracle flatness
		\cite[Theorem~B.8.11]{GreuelLossenShustin2007} that $g$ is flat.
		The special fiber is given by $s=0$, $\lambda=0$ and $uv=0$.
		Its singular locus is the whole $x$-axis.
		
		Let $\Omega\subset\mathbb C^{k+2}$ be any bounded open neighborhood
		of $0$. We are going to see that, no matter how we choose $\Omega$,
		we cannot get a locally trivial topological fibration over a nonempty
		complex Zariski-open subset of a small connected neighborhood of $0$
		in the base. Take $a,M>0$ such that $\Omega$ contains the polydisc
		given by
		\[
		|s|,|x|,|u|,|v|,\lVert\lambda\rVert_\infty<a
		\]
		and $\Omega\subset\{|x|<M\}$. Suppose that for some small polydisc
		$T$ centered at $0$ in the base and some proper closed complex analytic
		subset $\Delta\subsetneq T$ the restriction
		\[
		g:\Omega\cap g^{-1}(T\setminus\Delta)\longrightarrow T\setminus\Delta
		\]
		is a locally trivial topological fibration. We can assume that $T$
		is a polydisc since we can always restrict such a fibration to the
		complement of $\Delta$ in a smaller polydisc centered at $0$.
		
		The idea is to find a loop in each fiber, varying continuously with
		the parameter, which is homologous to zero in some fibers and is
		not homologous to zero in others. In order to do this we first make
		a change of base by the finite holomorphic map
		\[
		\pi:\mathbb C^k_{s,w,\lambda}\longrightarrow\mathbb C^k_{s,t,\lambda},
		\qquad \pi(s,w,\lambda)=(s,w^2,\lambda).
		\]
		Take $0<\delta<a$ small enough so that the polydisc
		\[
		P=\{(s,w,\lambda):|s|,|w|,\lVert\lambda\rVert_\infty<\delta\}
		\]
		satisfies $\pi(P)\subset T$ and let
		\[
		B=P\setminus\bigl(\{sw=0\}\cup\pi^{-1}(\Delta)\bigr).
		\]
		Since $\pi(P)$ is an open neighborhood of $0$, the analytic subset
		that we are removing from $P$ is proper. In particular $B$ is
		connected. By taking the pullback of our fibration by $\pi|_B$ we
		get a locally trivial topological fibration over $B$.
		
		Let $F_{s,t,\lambda}=\Omega\cap g^{-1}(s,t,\lambda)$ and
		$\mathbb S^1=\{z\in\mathbb C:|z|=1\}$. Given $(s,w,\lambda)\in B$,
		consider the map
		\[
		\gamma_{s,w,\lambda}:\mathbb S^1\longrightarrow F_{s,w^2,\lambda},
		\qquad e^{i\theta}\longmapsto(s,0,we^{i\theta},we^{-i\theta},\lambda)
		\]
		which is well defined since its image is contained in the polydisc
		that we took inside $\Omega$ and $uv-sx=w^2$. Observe that these
		loops vary continuously with $(s,w,\lambda)$. By means of a local
		trivialization we can see all the loops corresponding to points
		in a small coordinate ball in $B$ as loops in the same fiber.
		Joining two points of this ball by a path we get a homotopy between
		the corresponding loops. Therefore, if one of them is homologous
		to zero, so is the other one. Since $B$ is connected, we conclude
		that either $[\gamma_{s,w,\lambda}]=0$ in
		$H_1(F_{s,w^2,\lambda};\mathbb Z)$ for all $(s,w,\lambda)\in B$
		or it is different from zero for all of them.
		
		Suppose first that $|w^2/s|<a$. In this case we can fill in the
		loop with a disc. Indeed, the continuous map
		\[
		\{\zeta\in\mathbb C:|\zeta|\le1\}\longrightarrow F_{s,w^2,\lambda},
		\qquad
		\zeta\longmapsto
		\left(s,(|\zeta|^2-1)\frac{w^2}{s},w\zeta,w\overline\zeta,\lambda\right)
		\]
		takes values in the polydisc contained in $\Omega$ and we have that
		\[
		(w\zeta)(w\overline\zeta)-s(|\zeta|^2-1)\frac{w^2}{s}=w^2,
		\]
		so the disc is contained in the fiber. Its restriction to the
		boundary is precisely $\gamma_{s,w,\lambda}$. Hence
		$[\gamma_{s,w,\lambda}]=0$.
		
		Suppose now that $|w^2/s|>2M$. Since $|x|<M$ on $\Omega$, we have
		that $|sx/w^2|<1/2$ and therefore $uv=w^2+sx$ does not vanish at
		any point of $F_{s,w^2,\lambda}$. This allows us to consider the
		projection
		\[
		F_{s,w^2,\lambda}\longrightarrow\mathbb C^*,
		\qquad (s,x,u,v,\lambda)\longmapsto u,
		\]
		which takes our loop to $e^{i\theta}\mapsto we^{i\theta}$. This last
		loop represents a generator of $H_1(\mathbb C^*;\mathbb Z)$ and
		hence $[\gamma_{s,w,\lambda}]\ne0$.
		
		Finally, observe that both possibilities occur arbitrarily close
		to $0$ in $P\setminus\{sw=0\}$. For the first one take for instance
		$s=w$ and for the second one take $s=w^3$, with $\lambda=0$ and
		$w\ne0$ small enough in both cases. Since both inequalities are
		strict, each of them holds on a nonempty open subset of $P$ which
		therefore cannot be contained in $\pi^{-1}(\Delta)$. So both
		possibilities occur in $B$, a contradiction. In particular we
		cannot have an embedded fibration as in
		\Cref{prop:curve-topological-fibration}.
	\end{example}
	
	We finish this section by going back to \Cref{cor:varying-radius-types}.
	There we fixed the morphism and considered the Milnor fibers that we
	obtained by varying the arc. Let us see what we can say about the
	corresponding monodromies.
	
	\begin{corollary}[Jordan normal forms of Milnor monodromy]\label{cor:arc-monodromy}
		Let $f:(X,x)\to(Y,0)$ be a morphism of complex analytic germs.
		Given a nonconstant convergent arc $\gamma$ in $(Y,0)$, denote by
		$F_\gamma$ a closed Milnor fiber of the pullback of $f$ along
		$\gamma$ and by $T_{\gamma,j}$ the automorphism induced on
		$H^j(F_\gamma;\mathbb C)$ by going once around the origin in the
		positive direction. Then, as we vary $\gamma$ and the integer
		$j\geq 0$, we get only finitely many Jordan normal forms of
		$T_{\gamma,j}$ up to permutation of the blocks. Moreover, there
		exists a positive integer $M$ depending only on $f$ such that
		$T_{\gamma,j}^M$ is unipotent for all $\gamma$ and all $j$.
	\end{corollary}
	
	\begin{proof}
		Fix a relative embedding of $f$. By \Cref{cor:varying-radius-types}
		we have only finitely many possibilities for $F_\gamma$ up to
		homeomorphism. On the other hand, each $F_\gamma$ admits a finite
		triangulation since it is compact and semianalytic
		\cite[p.~1583]{Lojasiewicz1993}. Putting these two facts together
		we find that $b=\dim_{\mathbb C}H^j(F_\gamma;\mathbb C)$ is bounded
		independently of $\gamma$ and $j$.
		
		Let us look at the characteristic polynomial of $T_{\gamma,j}$.
		Its coefficients are integers since the monodromy acts on the
		integral cohomology modulo torsion. If $F_\gamma$ is empty, the
		characteristic polynomial is $1$. Otherwise, the projection of the
		reduced pullback onto the disc is a nonconstant germ of a holomorphic
		function. Hence, by the local monodromy theorem
		\cite[Th\'eor\`eme~(3.1.5)]{Le1982} (see also
		\cite[Theorem~1.1(1)]{LiuPenafortSanchisZach2024}), all the
		eigenvalues of $T_{\gamma,j}$ are roots of unity.
		
		Now the coefficient of $z^{b-k}$ is, up to sign, a sum of
		$\binom{b}{k}$ products of $k$ eigenvalues, each of them of modulus
		one. Hence its absolute value is at most $\binom{b}{k}$. Since
		$b$ is bounded, we have only finitely many possibilities for the
		characteristic polynomial.
		
		For each eigenvalue we only have to consider the different ways of
		writing its algebraic multiplicity as a sum of positive integers,
		that is, the possible sizes of the Jordan blocks associated with it.
		This proves the first assertion. Finally, take as $M$ the least
		common multiple of the orders of all the eigenvalues that appear
		(and $M=1$ if there are none). Then all the eigenvalues of each
		$T_{\gamma,j}^M$ are equal to $1$, as we wanted to prove.
	\end{proof}

	\section{Connectivity of nearby fibers}\label{sec:analytic-connectivity}
	In this section we prove \Cref{thm:B}. First we treat families over a
	curve with irreducible total space. Then using Flenner's local Bertini
	theorem and Grothendieck's connectedness theorem we show that for families
	with irreducible total space over an irreducible base of arbitrary
	dimension each nearby fiber is connected and the generic fibers are
	irreducible. Next we treat the reducible case over a curve, and we derive
	the connectedness of the nearby fibers for families of reduced isolated
	singularities. Finally, we show that the intersections of the components
	of the total space persist over each nearby parameter, and we prove the
	reduced intersection graph criterion.

	\subsection{The one-parameter result}\label{subsec:analytic-one-param}
	Throughout this subsection $f:(X,x)\to(\mathbb C,0)$ is a morphism of
	complex analytic germs with $X$ reduced. Denote by $X_0:=f^{-1}(0)$ the
	special fiber of $f$ with its scheme-theoretic structure
	$\cO_{X_0}=\cO_X/f\cO_X$, and by $\Red(X_0)$ the open subset of $X_0$ that
	consists of the points at which $X_0$ is reduced.

	\textbf{Active and vertical components.} We say that an irreducible
	component $X^i$ of $(X,x)$ is \emph{active} if $f|_{X^i}$ is nonconstant,
	i.e.\ if $X^i\not\subset X_0$, and we say that $X^i$ is \emph{vertical}
	otherwise. The \emph{active part} of $X$ is the union of its active
	components. We say that $f$ is \emph{active} if each irreducible component
	of $X$ is active. Because $X$ is reduced, this is the case if and only if
	$f$ is a nonzerodivisor on $\cO_{X,x}$. The vertical components are
	contained in $X_0$. So they do not meet the fibers $X_t$ with $t\neq0$.
	The reason for introducing this notion is the following well-known result.

	\begin{lemma}\label{lem:flat}
		Let $(X,x)$ be a reduced complex analytic germ, and let $t$ be an
		element of the maximal ideal of $\cO_{X,x}$. Suppose no irreducible
		component of $X$ is contained in $V(t)$. Then $t$ is a nonzerodivisor
		on $\cO_{X,x}$, and $\cO_{X,x}$ is flat over $\mathbb C\{t\}$.
	\end{lemma}
	In particular, if $f$ is active, then $f$ is flat at each point of $X_0$
	close enough to $x$.

	\textbf{Milnor fiber and intersection graph.}
	By L\^e's fibration theorem \cite{Le1977} for a sufficiently small good
	representative $f:X\cap\mathbb B_\epsilon\to D_\delta$ the restriction of $f$
	over $D_\delta\setminus\{0\}$ is a locally trivial topological fibration.
	Its fiber $F:=X_t\cap\mathbb B_\epsilon$ with $0<|t|\ll1$ is the \emph{Milnor
	fiber} of $f$, which is well-defined up to homeomorphism. Suppose
	$X=X^1\cup\cdots\cup X^r$ is reducible. Define the \emph{reduced
	intersection graph} $G(f)$ as follows. Its vertices are $X^1,\dots,X^r$,
	and $X^i$ and $X^j$ with $i\neq j$ are joined by an edge if $X^i\cap
	X^j\cap\Red(X_0)\neq\varnothing$ as germs at $x$.

	\begin{theorem}[Bobadilla--Greuel--Hamm, active form]\label{thm:BGH}
		Let $f:(X,x)\to(\mathbb C,0)$ be an active morphism of reduced complex
		analytic germs with Milnor fiber $F$. The following holds.
		\begin{enumerate}[label=\textup{(\arabic*)}]
			\item If $(X,x)$ is irreducible and $\Red(X_0)\neq\varnothing$, then $F$ is irreducible.
			\item If $X$ is reducible and $G(f)$ is connected, then $F$ is connected.
		\end{enumerate}
	\end{theorem}

	For flat one-parameter families of reduced curves the connectedness of
	the Milnor fiber was proved earlier by Buchweitz and Greuel in
	\cite[Theorem~4.2.2]{BuchweitzGreuel1980}.

	\begin{remark}[Vertical components cannot simply be discarded]\label{rem:active-part-warning}
		The vertical components of $X$ do not meet the nearby fibers. This is
		why \Cref{thm:BGH} is stated for active $f$. However, its hypotheses
		have to be verified on the active family. Indeed, the reducedness of
		$X_0$ and the connectedness of $G(f)$ are not inherited by the active
		part of $X$, because removing a vertical component can change both of
		them. For example, let $X:=V\bigl(y(y-x^2)\bigr)\subset(\mathbb C^2,0)$
		and $f:=y$. The irreducible components of $X$ are $X^1:=V(y)$ and
		$X^2:=V(y-x^2)$. The first one is vertical. We have
		$\cO_{X_0,0}\simeq\mathbb C\{x\}$, which is reduced, and $0\in X^1\cap
		X^2\cap\Red(X_0)$. So $G(f)$ is connected. But for $t\neq0$ the fiber
		$X_t=\{x^2=t\}$ consists of two points. So it is disconnected. After
		the vertical component $X^1$ is removed, the special fiber of the
		active component $X^2$ is given by $x^2=0$, and it is no longer
		reduced. So \Cref{thm:BGH} does not apply to the active family. Thus
		one cannot verify the hypotheses on $X$ first and discard the vertical
		components afterwards.
	\end{remark}
	\subsubsection{Preliminaries for one-parameter analytic families}

	We record two standard facts about one-parameter analytic families in the
	form in which we use them below.

	\textbf{Generically reduced components.} Suppose $(X,x)$ is reduced and
	irreducible. Set $A:=\cO_{X,x}$, and let $t:=f\in A$ be nonzero. Then the
	special fiber $X_0$ is the principal Cartier divisor defined by $t$. For an
	irreducible component $C$ of $X_0$ denote by $m_C$ its generic
	multiplicity.

	\begin{lemma}\label{lem:multiplicity-one-normalization}
		Let $C$ be an irreducible component of $X_0$. Suppose $X_0$ is
		generically reduced along $C$, i.e.\ $m_C=1$. Denote by
		$\nu:\widetilde X\longrightarrow X$ the normalization of $X$. Then $X$
		is normal at the generic point of $C$, the normalization is an
		isomorphism there, and the strict transform $\widetilde C$ of $C$
		appears with coefficient one in $\divi_{\widetilde X}(f\circ\nu)$.
	\end{lemma}

	\begin{proof}
		Denote by $\mathfrak p$ the prime ideal of height one in $A$ that
		corresponds to $C$. Because $X_0$ is generically reduced along $C$, the
		local ring $A_{\mathfrak p}/tA_{\mathfrak p}$ is reduced. But it is of
		dimension zero. So it is a field. Hence $\mathfrak pA_{\mathfrak
		p}=tA_{\mathfrak p}$, i.e.\ the maximal ideal of the one-dimensional
		local domain $A_{\mathfrak p}$ is generated by $t$. Thus $A_{\mathfrak
		p}$ is a regular local ring of dimension one, i.e.\ a discrete
		valuation ring. In particular, $A_{\mathfrak p}$ is normal. So the
		normalization is an isomorphism at the generic point of $C$. The
		valuation of $t$ in $A_{\mathfrak p}$ is one, and this is the
		coefficient of $\widetilde C$ in $\divi_{\widetilde X}(f\circ\nu)$.
	\end{proof}

	\textbf{Normality of the general fibers.} Suppose
	$f:(X,x)\to(\mathbb C,0)$ is flat and $X$ is normal. Then for a
	sufficiently small representative the fiber $X_t$ is normal for each $t$
	with $0<|t|\ll1$. Here the fibers are of arbitrary dimension. Indeed,
	denote by $N$ the set of points of $X$ at which the fiber of $f$ is not
	normal. Then $N$ is analytic, and $f(N)$ has empty interior (see
	\cite[Section~6 and Theorem~6.2(2)(ii)]{Greuel2017}). Suppose
	$N\setminus f^{-1}(0)$ accumulates at $x$. Then by the complex curve
	selection lemma \cite[Lemma~2.36]{LeMassey2005} there exists a holomorphic
	arc in $N$ through $x$ on which $f$ is nonconstant. So by the open mapping
	theorem $f(N)$ contains a neighborhood of $0$, which is a contradiction.
	Thus $N\subset f^{-1}(0)$ after $X$ is replaced by a smaller
	representative. Finally, note that a connected normal fiber is irreducible.

	\subsubsection{Multiplicity and extraction of a root}\label{subsec:analytic-multiplicity}

	Next we show that the number of connected components of a general fiber
	divides the multiplicity of each irreducible component of the special
	fiber. We prove this for complex analytic germs using the monodromy of the
	fibration, which makes explicit the relation with the arguments of
	Bobadilla and Hamm.

	\begin{proposition}[Multiplicity and extraction of a root]\label{prop:multiplicity}
		Let $f:(X,x)\longrightarrow(\mathbb C,0)$ be an active morphism from a
		normal irreducible complex analytic germ. Let $f:X\to\Delta$ be a
		sufficiently small representative. Assume its general fibers are
		normal. Denote by $r:=b_0(X_t)$ the number of connected components of
		the fiber $X_t$ for $0<|t|\ll1$. Then, after the representative is
		replaced by a smaller one, there exists a holomorphic function
		$s\in\cO_{X,x}$ such that
		\[
		f=s^r.
		\]
		Let $\divi_X(f)=\sum_{\alpha=1}^N m_\alpha C_\alpha$ be the Weil
		divisor of the special fiber. Then $r\mid m_\alpha$ for each $\alpha$,
		and so
		\[
		r\mid\gcd(m_1,\ldots,m_N).
		\]
		Furthermore, $r$ is the number of irreducible components of a general
		fiber. In particular, if the multiplicities are relatively prime, then
		the general fiber is connected, and hence it is irreducible.
	\end{proposition}

	\begin{proof}
		Set $\Deltaast:=\Delta\setminus\{0\}$ and $\Xast:=f^{-1}(\Deltaast)$.
		Because $X$ is irreducible and $X_0$ is a proper analytic subset of
		$X$, the space $\Xast$ is connected. For a good representative the
		restriction $f:\Xast\longrightarrow\Deltaast$ is a locally trivial
		topological fibration. Its fiber $X_t$ has $r$ connected components.

		\emph{The component covering.} Denote by $\Sigma^*$ the quotient of
		$\Xast$ by the equivalence relation whose classes are the connected
		components of the fibers $X_t$ with $t\in\Deltaast$, equipped with the
		quotient topology. Denote by $\sigma:\Xast\to\Sigma^*$ the quotient map
		and by $p:\Sigma^*\to\Deltaast$ the map induced by $f$. We claim that
		$p$ is a covering map of degree $r$. Indeed, let $U\subset\Deltaast$ be
		a connected open set over which the fibration is trivial, and let
		$\Phi:f^{-1}(U)\to F\times U$ be the corresponding trivialization. Let
		$F=F_1\sqcup\cdots\sqcup F_r$ be the decomposition of the Milnor fiber
		into connected components. Because $F$ is a complex analytic space, it
		is locally connected. So each $F_j$ is open in $F$. The connected
		components of the fibers over $U$ are the sets
		$\Phi^{-1}(F_j\times\{t\})$ with $t\in U$ and $1\le j\le r$. Consider
		the map $f^{-1}(U)\to\{1,\dots,r\}\times U$ that sends a point to the
		index of its component and to its parameter. It is the composition of
		$\Phi$ with the product of the open map $F\to\{1,\dots,r\}$ and the
		identity. So it is continuous, surjective and open, and it is constant
		exactly on the equivalence classes. Hence it induces a homeomorphism
		$p^{-1}(U)\cong\{1,\dots,r\}\times U$ over $U$. Thus $p$ is a covering
		map of degree $r$. Finally, $\Sigma^*$ is connected because it is the
		image of the connected space $\Xast$ under $\sigma$.

		\emph{Classification.} The fundamental group of $\Deltaast$ is
		infinite cyclic. So a connected covering of $\Deltaast$ of degree $r$
		corresponds to the unique subgroup of index $r$. Hence it is isomorphic
		over $\Deltaast$ to the covering
		\[\widetilde\Delta^*:=\{u\in\mathbb C:\ 0<|u|<\delta^{1/r}\}\longrightarrow\Deltaast,\qquad u\longmapsto u^r,
		\]
		where $\Delta=\{|t|<\delta\}$. Fix such an isomorphism
		$\Sigma^*\cong\widetilde\Delta^*$ over $\Deltaast$ and set
		\[
		s^*:=\bigl(\Xast\xrightarrow{\ \sigma\ }\Sigma^*\cong\widetilde\Delta^*\bigr):\Xast\longrightarrow\mathbb C^*.
		\]
		Then $s^*$ is continuous, it is constant on the connected components
		of each fiber, and $(s^*)^r=u^r\circ\sigma=p\circ\sigma=f$. In
		particular, the $r$ connected components of a fiber $X_t$ correspond
		bijectively to the $r$th roots of $t$, and the monodromy of
		the fibration permutes them cyclically.

		\emph{Holomorphy of $s^*$.} Let $U\subset\Deltaast$ be a simply
		connected open set, and let $u_U$ be a holomorphic branch of $t^{1/r}$
		on $U$. Let $E$ be a connected component of $f^{-1}(U)$. On $E$ both
		$s^*$ and $u_U\circ f$ are continuous $r$th roots of the nowhere
		vanishing function $f$. So their quotient is a continuous function on
		the connected set $E$ with values in the finite group of the $r$th
		roots of unity. Hence it is constant, i.e.\ $s^*|_E=\zeta_E\,(u_U\circ
		f)|_E$ for some $\zeta_E$ with $\zeta_E^r=1$. Because $f$ is
		holomorphic, $s^*$ is holomorphic on $f^{-1}(U)$. But these open sets
		cover $\Xast$. Thus $s^*:\Xast\to\mathbb C^*$ is a holomorphic function
		with $(s^*)^r=f$. This is the local form of weak Stein factorization
		for the component covering (cf.\ \cite[Theorem~2.1]{Hamm2020}).

		Because $|s^*|=|f|^{1/r}$, the function $s^*$ is locally bounded near
		$X_0$. Because $X$ is normal, by the Riemann extension theorem $s^*$
		extends uniquely across $X_0$ to a function $s\in\cO_{X,x}$. The
		holomorphic functions $s^r$ and $f$ agree on the dense open subset
		$\Xast$ of $X$. Therefore, $f=s^r$.

		Taking Weil divisors we get $\divi_X(f)=r\divi_X(s)$. Thus $r$ divides
		each coefficient $m_\alpha$, and hence it divides their greatest common
		divisor. Finally, a normal complex space is locally irreducible. So its
		irreducible components are open and closed. Hence for a normal general
		fiber the connected components and the irreducible components coincide.
	\end{proof}

	\subsubsection{Irreducibility in the one-parameter case}\label{subsec:proof-BGH1}

	\begin{proof}[Proof of Theorem~\ref{thm:BGH}\textup{(1)}]
		Because $X$ is reduced and $f$ is active, by \Cref{lem:flat} $X$ is
		flat over $\mathbb C\{t\}$. Denote by $\nu:\widetilde
		X\longrightarrow X$ the normalization of $X$. Then $\widetilde X$ is
		normal and irreducible, and $f\circ\nu$ is active. Because
		$\Red(X_0)$ is a nonempty open subset of $X_0$, it contains a nonempty
		open subset of an irreducible component $C$ of $X_0$. But the set of
		points at which $X_0$ is not reduced is closed and analytic. So $X_0$
		is generically reduced along $C$. Then by
		\Cref{lem:multiplicity-one-normalization} the strict transform
		$\widetilde C$ of $C$ appears in $\divi_{\widetilde X}(f\circ\nu)$ with
		multiplicity one. After the representative is replaced by a smaller
		one, the general fibers of $\widetilde X\to\Delta$ are normal. Denote
		by $r$ the number of their connected components. Applying
		\Cref{prop:multiplicity} to $f\circ\nu$ we get $r\mid 1$. Hence $r=1$.
		So the general fiber $\widetilde X_t$ is connected and normal, and thus
		it is irreducible. The finite morphism $\nu_t:\widetilde
		X_t\longrightarrow X_t$ is surjective, and the image of an irreducible
		analytic space under a finite holomorphic map is irreducible.
		Therefore, $X_t$ is irreducible for each $t\neq0$ close enough to $0$.
	\end{proof}

	\begin{remark}
		The proof gives more than Theorem~\ref{thm:BGH}\textup{(1)}. Suppose
		$\divi_{\widetilde X}(f\circ\nu)=\sum m_\alpha C_\alpha$. Then the
		number $r$ of irreducible components of a general fiber of
		$\widetilde X$ divides each $m_\alpha$. Thus the theorem corresponds
		to the extremal case in which one of the coefficients is equal to one.
	\end{remark}

	\subsection{Flenner's local Bertini theorem}\label{subsec:flenner}
	The arguments with hyperplane sections in this section rely on Flenner's
	local versions of the theorems of Bertini \cite{Flenner1977}. Because we
	use them repeatedly, we state them here in the form in which we apply
	them. Let $(A,\mathfrak m)$ be the local ring of a complex analytic germ,
	and let $I=(f_1,\dots,f_n)$ be an ideal contained in $\mathfrak m$. For
	$\lambda=(\lambda_1,\dots,\lambda_n)\in\mathbb C^n$ set
	$f_\lambda:=\lambda_1f_1+\dots+\lambda_nf_n$. We say that $I$ is the
	\emph{linear system} spanned by $f_1,\dots,f_n$, and that
	$V(I)\subset\Spec A$ is its \emph{base locus}. We say that a statement
	holds for \emph{general} $\lambda$ if it holds for each $\lambda$ in a
	nonempty Zariski-open subset of $\mathbb C^n$. For a property $P$ of local
	rings we say that $A$ satisfies $P$ \emph{off} $V(I)$ if $A_{\mathfrak p}$
	satisfies $P$ for each prime $\mathfrak p$ that does not contain $I$.

	\begin{theorem}[Flenner, {\cite[Section~4; Theorems~4.6 and~4.10]{Flenner1977}}]\label{thm:flenner}
		Preserve the setup from above. The following holds.
		\begin{enumerate}[label=\textup{(\roman*)}]
			\item\label{flenner-i} Suppose $A$ is normal off $V(I)$. Then $A/f_\lambda A$ is normal off $V(I)$ for general $\lambda$.
			\item\label{flenner-ii} Suppose $A$ is a normal domain and $\dim A/I\le\dim A-3$. Then $A/f_\lambda A$ is reduced and irreducible for general $\lambda$.
		\end{enumerate}
	\end{theorem}

	In \ref{flenner-ii} the quotient $A/f_\lambda A$ satisfies Serre's
	condition $(S_1)$ because $A$ satisfies $(S_2)$ and $f_\lambda$ is a
	nonzerodivisor. Its minimal primes do not contain $I$. Indeed, each prime
	that contains $I$ is of height at least three in $A$, and hence of height
	at least two in the quotient. So by \ref{flenner-i} the quotient is normal
	at its minimal primes, i.e.\ it is generically reduced. But a ring that
	satisfies $(S_1)$ and is generically reduced is reduced. The condition
	$\dim A/I\le\dim A-3$ in \ref{flenner-ii} is essential. It cannot be
	relaxed to $\dim A/I\le\dim A-2$. Indeed, consider the pencil
	$(u,v)=(x^2z,\,y^2-x^2)$ on $(\mathbb C^3,0)$ from
	\Cref{ex:mixed-special-fiber} with $I=(u,v)$. Then $A$ is regular, $\dim
	A/I=\dim A-2$, and each member $v-su$ of the pencil is reducible.

	In the applications $f_1,\dots,f_n$ are of one of the following three
	kinds. First, they are the coordinates of an ambient embedding of the
	germ. Then $I=\mathfrak m$, and $f_\lambda$ defines a general hyperplane
	through the distinguished point. Second, they are the pullbacks of such
	coordinates under a finite map. Then $I$ is $\mathfrak m$-primary, and the
	base locus is again the closed point. Third, they are the coordinates on
	the base of a morphism to $(\mathbb C^k,0)$. Then $V(I)$ is the special
	fiber. In each of these cases the set of exceptional $\lambda$ is a proper
	algebraic subset of $\mathbb C^n$. So finitely many such conditions can be
	imposed simultaneously.

	\subsection{Connectedness and generic irreducibility}\label{subsec:analytic-higher-irreducible}

	In this subsection we prove case \textup{(1)} of \Cref{thm:B}. First we
	study the hyperplane sections of the source that we use to reduce the
	relative dimension to one. Then we treat families of curves by cutting the
	base down to a curve and applying Grothendieck's connectedness theorem. To
	prove the main result we combine the two when the base is normal. Finally,
	we normalize the source and the base simultaneously to treat each reduced
	irreducible base.

	\begin{proposition}[Relative components under general hyperplane sections]\label{prop:relative-component-survival}
		Let $h:(W,w)\longrightarrow(T,0)$ be a morphism of complex analytic
		germs. Assume $(T,0)$ is normal of dimension $k\ge1$, $W$ is reduced
		of pure dimension $k+r$ with $r\ge1$, and each nonempty fiber of $h$
		is of pure dimension $r$. Fix an integer $a$ with $0\le a\le r-1$.
		Embed $(W,w)$ in a smooth ambient germ over $T$, and let
		$H_1,\dots,H_a$ be sufficiently general relative hyperplanes through
		$w$. Set $W^{(0)}:=W$ and $W^{(j)}:=W\cap H_1\cap\cdots\cap H_j$. Then
		the hyperplanes and a common representative given by a finite
		projection can be chosen so that there exists a proper closed complex
		analytic subset $\Delta_{\mathrm{comp}}\subsetneq T$ such that the
		following holds.
		\begin{enumerate}[label=\textup{(\roman*)}]
			\item For each $t\in T$ each irreducible component of $W_t$ meets $W^{(a)}_t$, and its successive intersections with the $H_j$ are of the expected dimensions.
			\item For each $t\in T\setminus\Delta_{\mathrm{comp}}$, if $W_t$ is reducible, then $W^{(a)}_t$ is reducible.
			\item For each $t\in T$ each connected component of $W_t$ meets $W^{(a)}_t$. In particular, if $W^{(a)}_t$ is connected, then $W_t$ is connected.
		\end{enumerate}
		The same holds for
		\[
		W^{(j)}:=V_W(\ell_1\circ\kappa,\ldots,\ell_j\circ\kappa),
		\]
		where $\kappa:(W,w)\to(V,v)$ is a finite morphism of pointed complex
		analytic germs, $(V,v)$ is embedded in a smooth ambient germ, and the
		$\ell_i$ are sufficiently general ambient linear forms that vanish at
		$v$. Here no compatibility between $\kappa$ and $h$ is required. In
		both cases the choices can be made simultaneously with any additional
		conditions from \Cref{thm:flenner} that hold on nonempty Zariski-open
		subsets of the same space of coefficients.
	\end{proposition}

	\begin{proof}
		
        		The assertions \textup{(i)}, \textup{(ii)} and \textup{(iii)} are 
		about the fibers over each point of a representative of the base. So 
		we have to fix representatives of $W$ and of the sections $W^{(j)}$. 
		Below we construct a finite map $\Phi=(h,L_1,\ldots,L_r)$ from $W$ to 
		$T\times\mathbb C^r$. We take $W$ to be the preimage under $\Phi$ of 
		a product $T\times P$, where $P$ is a polydisc, and we take each 
		$W^{(j)}$ to be the corresponding section of this $W$, without 
		replacing it by a smaller neighborhood.
        
    Fix an embedding
		$(T,0)\subset(\mathbb C^M,0)$, and write the relative embedding as
		$(W,w)\subset(\mathbb C^N_u\times T,(0,0))$. The equation of a
		relative affine hyperplane through $w$ is of the form
		$L_i(u,t)=\lambda_i(u)+\mu_i(t)$, where $\lambda_i$ is a linear form
		on $\mathbb C^N$ and $\mu_i$ is the restriction to $T$ of a linear
		form on $\mathbb C^M$. We say that the hyperplane is \emph{vertical}
		if $\mu_i=0$.

		Denote by $\Sigma$ the set of points of $W$ at which $h$ is not
		smooth. It is a closed analytic subset of $W$. Each irreducible
		component of $W$ dominates $T$. Indeed, otherwise by the dimension
		formula the fiber of $h$ through a general point of this component is
		of dimension greater than $r$. Because $W$ is reduced and the ground
		field is of characteristic zero, $h$ is smooth on a dense open subset
		of each irreducible component of $W$. Hence $\dim\Sigma\le k+r-1$. We
		choose the first $a$ hyperplanes general enough so that
		\[
		\dim\bigl(\Sigma\cap V(L_1,\ldots,L_a)\bigr)
		\le k+r-a-1.
		\tag{$\dagger$}
		\]
		More precisely, we impose this bound on the dimension of the
		algebraic cone $C_w\Sigma\cap V(L_1,\ldots,L_a)$, where $C_w\Sigma$ is
		the tangent cone of $\Sigma$ at $w$. For the full linear system the
		bound holds for general linear sections. It holds for the system of
		vertical hyperplanes, too. Indeed, the base locus of this system on
		$C_w\Sigma$ is contained in $\{u=0\}$. So it is of dimension at most
		$k$, whereas $k+r-a-1\ge k$. A general flag cuts successively each
		component whose dimension exceeds this bound on the dimension of the
		base locus. Thus in each of the two systems the bound 
		$\dim\bigl(C_w\Sigma\cap V(L_1,\ldots,L_a)\bigr)\le k+r-a-1$ holds 
		for some $a$-tuple. Because $C_w\Sigma$ is an algebraic cone, by the 
		upper semicontinuity of the dimension of the fibers of the projective 
		incidence correspondence this bound holds on a nonempty Zariski-open 
		subset of the space of coefficients. Then $(\dagger)$ follows because 
		an analytic germ and its tangent cone are of the same dimension, and 
		$C_w\bigl(\Sigma\cap V(L_1,\ldots,L_a)\bigr)\subset C_w\Sigma\cap 
		V(L_1,\ldots,L_a)$.
		
        Complete these equations to $r$ forms $L_1,\ldots,L_r$ such that
		$\ker(\lambda_1,\ldots,\lambda_r)\cap C_w(|W_0|)=\{0\}$, where
		$C_w(|W_0|)$ is the tangent cone at $w$ of the special fiber with its
		reduced structure. This condition holds on a nonempty Zariski-open
		subset, too. Indeed, the projectivized tangent cone is of dimension
		$r-1$. So a general linear subspace of codimension $r$ does not meet
		it, and by the projective incidence correspondence the set where the
		condition fails is closed. Thus the condition can be imposed
		simultaneously with $(\dagger)$ in the irreducible space of
		coefficients of the ordered $r$-tuples of forms. Because the
		projection onto the first $a$ forms is open, the resulting $a$-tuples
		still contain a nonempty Zariski-open set.

		Consider the germ
		\[
		\Phi:=(h,L_1,\ldots,L_r):(W,w)
		\longrightarrow(T\times\mathbb C^r,(0,0)).
		\]
		Because $\mu_i(0)=0$ and 
		$\ker(\lambda_1,\ldots,\lambda_r)\cap C_w(|W_0|)=\{0\}$, the point 
		$w$ is isolated in $\Phi^{-1}(0,0)$. So by the Weierstrass 
		Preparation Theorem (see \cite[Proposition~1), p.~63]{GrauertRemmert1984}) 
		$\Phi$ is finite.
		Choose a finite representative $\Phi:W\longrightarrow T\times P$, where
		$T$ is a connected normal representative of the base germ and
		$P\subset\mathbb C^r$ is a connected polydisc, small enough so that
		the fibers of $h$ are of pure dimension $r$ and $(\dagger)$ holds on
		this representative. Denote by $v_1,\ldots,v_r$ the coordinates on
		$P$, and set $P_j:=P\cap\{v_1=\cdots=v_j=0\}$. Then
		$W^{(j)}=\Phi^{-1}(T\times P_j)$ for $0\le j\le a$.

		Fix $t\in T$. Let $D$ be an irreducible component of $W_t$ with its
		reduced structure. Then $D$ maps finitely to $P$. Its image is a
		closed analytic subset of dimension $r$. So it is equal to $P$ because
		$P$ is irreducible. More generally, suppose one of the successive
		intersections is of pure dimension $r-j$. Then by the same dimension
		count each of its irreducible components maps finitely onto $P_j$.
		Thus each such component meets $\{v_{j+1}=0\}$, and $v_{j+1}$ does not
		vanish identically on it. So by the principal ideal theorem its
		intersection with this hyperplane is of pure dimension $r-j-1$.
		Applying this argument with $D$ in place of $W_t$ we get that $D\cap
		W^{(j)}_t$ is nonempty and of pure dimension $r-j$ for each $0\le j\le
		a$. This proves \textup{(i)}. Because each connected component of
		$W_t$ contains an irreducible component, \textup{(iii)} follows from
		\textup{(i)}.

		Consider \textup{(ii)}. Here, in addition, we have to ensure that
		distinct irreducible components of $W_t$ do not have the same section.
		Set $B:=\Phi(\Sigma)$. Because $\Phi$ is finite, $B$ is a closed
		analytic subset of $T\times P$. Because $W^{(a)}$ is the full preimage
		of $T\times P_a$, we have $B\cap(T\times P_a)=\Phi(\Sigma\cap
		W^{(a)})$. Thus by $(\dagger)$
		\[
		\dim\bigl(B\cap(T\times P_a)\bigr)
		\le k+r-a-1<\dim(T\times P_a).
		\]
		Choose $(t_*,v_*)\in(T\times P_a)\setminus B$, and set
		$\Delta_{\mathrm{comp}}:=\{t\in T:(t,v_*)\in B\}$. This is a closed
		complex analytic subset of $T$, and it is proper because it does not
		contain $t_*$. Let $t\in T\setminus\Delta_{\mathrm{comp}}$. Because
		each irreducible component $D$ of $W_t$ maps onto $P$, there exists a
		point $p_D\in D\cap W^{(a)}_t$ with $\Phi(p_D)=(t,v_*)$. This point
		does not lie in $\Sigma$. So the fiber $W_t$ is smooth at $p_D$, and
		thus $p_D$ belongs to no other irreducible component of $W_t$. Note
		that $W_t$ has finitely many irreducible components because each of
		them maps onto $P$ under the finite map $\Phi$. Suppose $W^{(a)}_t$ is
		irreducible. Because $W^{(a)}_t$ is covered by the finitely many
		closed analytic subsets $D\cap W^{(a)}_t$, it is contained in one
		irreducible component $D_0$ of $W_t$. But for $D\ne D_0$ the point
		$p_D$ lies in $W^{(a)}_t$ and it does not lie in $D_0$, which is a
		contradiction. Hence if $W_t$ is reducible, then so is $W^{(a)}_t$.

		Consider next the linear system pulled back by the finite morphism
		$\kappa$. Set $L_i:=\ell_i\circ\kappa$. Because $\kappa$ is finite,
		$\kappa(\Sigma)$ and $\kappa(|W_0|)$ are complex analytic germs of
		dimension at most $k+r-1$ and of dimension $r$, respectively. General
		ambient linear forms $\ell_1,\ldots,\ell_a$ cut $\kappa(\Sigma)$ down
		to dimension at most $k+r-a-1$, and they can be completed to $r$ forms
		whose common zero set on $\kappa(|W_0|)$ is isolated at $v$. By the
		arguments with the tangent cones and the projective incidence
		correspondence from above both conditions hold on nonempty
		Zariski-open subsets of the full space of coefficients. Pulling back
		by $\kappa$ we get $(\dagger)$, and we get that the fiber of
		$(h,L_1,\ldots,L_r)$ over the origin is isolated. Then the
		construction of the finite representative and the proofs of
		\textup{(i)}, \textup{(ii)} and \textup{(iii)} go through unchanged
		with these functions $L_i$.

		Finally, each additional condition from \Cref{thm:flenner} that holds
		on a nonempty Zariski-open subset of the chosen space of coefficients
		of the hyperplanes can be imposed simultaneously with the open
		conditions from above. For general affine hyperplanes this space
		includes the coefficients $\mu_i$ on the base. Note that a Bertini
		condition for this full system is not automatically a condition for
		its subsystem of vertical hyperplanes. For the system pulled back by
		$\kappa$ the ambient coordinates at $v$ generate an ideal in
		$\cO_{W,w}$ which is primary to the maximal ideal. So the conditions
		from \Cref{thm:flenner} that apply to this system can be imposed
		simultaneously, too.
	\end{proof}

	Next we show that connectedness of the fibers in a fixed ball
	specializes from a dense set of parameters to each parameter.

	\begin{lemma}[Specialization of connectedness with transverse boundary]\label{lem:connected-specialization}
		Use the representative of \Cref{prop:curve-topological-fibration} and
		set $C_t:=|X_t|\cap \mathbb B_\epsilon$. Suppose $C_t$ is
		nonempty and connected for each $t$ in a subset $D$ of $|T|$ which is
		dense in the Euclidean topology. Then $C_t$ is nonempty and connected
		for each $t\in T$.
	\end{lemma}

	\begin{proof}
		Passing to the reduced base does not change the underlying spaces of
		the fibers. So we can assume that the base is reduced. Set $X^\epsilon:=|X|\cap(\overline{\mathbb B}_\epsilon\times T)$  and 
		$K_t:=|X_t|\cap\overline{\mathbb B}_\epsilon$. The
		restriction $p:X^\epsilon\to |T|$ of the family to the closed ball is
		proper. Each point of $K_t\cap\mathbb S_\epsilon$ is a smooth point of
		the fiber at which the fiber is transverse to the sphere. Thus the
		compact set $K_t\cap\mathbb S_\epsilon$ has an inward collar in $K_t$.
		In particular, $K_t=\overline{C_t}$. Furthermore, pushing the boundary
		slightly inward along the collar gives a homotopy inverse to the
		inclusion $C_t\hookrightarrow K_t$. So this inclusion induces a
		bijection on connected components. Hence $K_t$ is connected for each
		$t\in D$. Because $p$ is proper, $p(X^\epsilon)$ is closed. But it
		contains the dense subset $D$. So $K_t$ is nonempty for each $t\in
		T$, and then by the collar $C_t$ is nonempty, too.

		Suppose $K_{t_*}=A_1\sqcup A_2$ is a separation into two nonempty
		compact sets for some $t_*\in T$. Choose disjoint open neighborhoods
		$V_1$ and $V_2$ of $A_1$ and $A_2$ in $\mathbb C^N$. Then $K_t\subset
		V_1\cup V_2$ for each $t$ in a neighborhood of $t_*$. Indeed, because
		$p$ is proper, the image under $p$ of the closed subset
		$X^\epsilon\setminus((V_1\cup V_2)\times T)$ is closed, and it does
		not contain $t_*$.

		Each $A_i$ is open in $K_{t_*}$. An inward collar moves each point of
		$A_i\cap\mathbb S_\epsilon$ to a point of $A_i\cap\mathbb B_\epsilon$.
		Thus $A_i\cap\mathbb B_\epsilon$ contains a nonempty open subset of
		the fiber. Because the fiber is of pure positive dimension, this
		subset is not contained in the finite set $S_{t_*}$. Choose a point
		$a_i\in A_i\cap\mathbb B_\epsilon$ that is not in $S_{t_*}$. Then $f$
		is smooth at $a_i$. So there exists a neighborhood of $a_i$ contained
		in $\mathbb B_\epsilon\times T$ and in $V_i\times T$ on which $f$ is a
		product projection, and this neighborhood meets each fiber close
		enough to the fiber over $t_*$. Hence for each $t$ close enough to
		$t_*$ the set $K_t$ meets both $V_1$ and $V_2$, and so it is
		disconnected. This is a contradiction because $D$ is dense.
		Therefore, $K_t$ is connected for each $t\in T$, and hence so is
		$C_t$.
	\end{proof}

	Note that the proof of the lemma uses the control of the boundary on the
	fixed representative and the fact that the relative nonsmooth locus is
	finite over the base. The fibers are allowed to have embedded nilpotents,
	and no reducedness hypothesis is needed beyond what
	\Cref{prop:curve-topological-fibration} gives off this locus.

	Next we treat families of curves. This is the case to which the general
	case is reduced by hyperplane sections.

	\begin{proposition}[Curve families over an irreducible base]\label{lem:normal-base-curve}
	Let $g:(Z,z)\to(Y,0)$ be a morphism of reduced irreducible complex
	analytic germs with $\dim Y=k\ge1$ and $\dim Z=k+1$. Assume each nonempty
	fiber of $g$ is of pure dimension one, and the scheme-theoretic special
	fiber $Z_0$ is generically reduced along each of its irreducible
	components. Then the ball and the representative in
	\Cref{prop:curve-topological-fibration} can be chosen so that
	$Z_t\cap\mathbb B_\epsilon$ is nonempty and connected for each $t\in T$.
	Furthermore, if $Z$ is normal, then there exists a connected dense complex
	Zariski-open subset $U$ of $T$ such that
	$Z_t\cap\mathbb B_\epsilon$ is smooth and irreducible for each $t\in U$.
	\end{proposition}

	\begin{proof}
	After $Z$ is replaced by a smaller representative, the scheme $Z_0$ is
	smooth off $z$. Choose the representative of
	\Cref{prop:curve-topological-fibration}. Denote by $\Delta$ the
	corresponding closed analytic subset of $T$, and set $U:=T\setminus\Delta$
	and $F_t:=|Z_t|\cap\mathbb B_\epsilon$. Recall that $U$ is connected and
	that the fibers $F_t$ form a locally trivial fibration over $U$. Choose
	$\epsilon$ small enough so that the branches $C_1,\ldots,C_b$ of $|Z_0|$
	meet only at $z$ and each $C_i\cap\mathbb S_\epsilon$ is a circle. First
	we show that $F_t$ is connected for each $t\in U$.

	As we showed in the proof of \Cref{prop:curve-topological-fibration}, $g$
	is locally a product at each smooth point of $Z_0$. So through each such
	point there is a holomorphic section of $g$. Furthermore, for each circle
	$C_i\cap\mathbb S_\epsilon$ and each $t$ close enough to $0$ we get a
	connected subset $P_i(t)$ of $F_t$ near this circle as follows. Cover the
	circle by finitely many charts on which $g$ is a product projection.
	Because the fibers are transverse to $\mathbb S_\epsilon$, the inward part
	of each chart is a product chart whose fiber is a half-disc. Choose the
	charts in a cyclic chain so that the inward parts of each two consecutive
	charts overlap on the special fiber. Sections through points of these
	finitely many overlaps ensure that the overlaps remain nonempty after $T$
	is replaced by a smaller representative. So the union $P_i(t)$ of the
	fibers over $t$ of the inward parts of the charts is connected. The charts
	for distinct circles can be chosen to be disjoint, and by compactness
	they contain each boundary point of each nearby fiber.

	Choose a section $s_i:T\to Z$ through an interior point of the collar of
	$C_i$ so that $s_i(t)\in P_i(t)$. For $t\in U$ denote by $\sigma_i(t)$
	the connected component of $F_t$ that contains $s_i(t)$. The closure of
	each connected component of $F_t$ meets the boundary sphere. Indeed,
	otherwise this closure is a compact complex analytic subset of the ball
	of positive dimension, which is impossible. So each connected component of
	$F_t$ meets $P_i(t)$ for some $i$, and thus it is equal to $\sigma_i(t)$.
	Because the fibers $F_t$ form a locally trivial fibration over $U$, their
	connected components are the sheets of a covering of $U$, and each
	$\sigma_i$ is a continuous section of this covering. Because $U$ is
	connected, two such sections agree either at each point or at no point of
	$U$. Thus the relation
	\[
	 i\sim j\quad\Longleftrightarrow\quad\sigma_i(t)=\sigma_j(t)
	\]
	does not depend on $t\in U$. Denote its equivalence classes by
	$Q_1,\ldots,Q_\ell$. For each class $Q_a$ denote by $\mathcal K_a$ the
	union of the components $\sigma_i(t)$ with $i\in Q_a$ and $t\in U$. Then
	each $\mathcal K_a$ is open and closed in $Z\cap(\mathbb B_\epsilon\times
	U)$, and these sets partition $Z\cap(\mathbb B_\epsilon\times U)$.

	Let $p$ be a point of $C_i\setminus\{z\}$. We claim that for each $t\in U$
	close enough to $0$ the fiber over $t$ of a sufficiently small product
	chart at $p$ is contained in $\sigma_i(t)$. Indeed, join $p$ to the chosen
	collar by a path in the connected smooth curve $C_i\setminus\{z\}$. Cover
	this path by finitely many product charts such that each two consecutive
	charts overlap at a point of the special fiber. As before, sections
	through these points ensure that the overlaps remain nonempty after the
	base is replaced by a smaller representative. So the fibers of these
	charts, which are connected, join the fiber of the chart at $p$ to
	$P_i(t)$. In particular, among the sets $\mathcal K_a$ only the one with
	$i\in Q_a$ can accumulate at $p$.

	Suppose $\ell\ge2$. Assume first that $k\ge2$. Choose $k-1$ linear forms
	$h_1,\ldots,h_{k-1}$ in an ambient embedding of $(Y,0)$ such that the
	support of
	\[
	 \Gamma:=Y\cap V(h_1,\ldots,h_{k-1})
	\]
	is of dimension one and $|\Gamma|\cap\Delta\subset\{0\}$ as germs. Such
	forms are obtained successively by choosing each form so that it cuts
	each irreducible component of positive dimension of the preceding
	intersections with $Y$ and with $\Delta$. If $k=1$, set $\Gamma:=Y$. Set
	$W:=g^{-1}(\Gamma)$. Each irreducible component of $(W,z)$ is of
	dimension at least two because $W$ is cut out in $Z$ by $k-1$ equations,
	and it is of dimension at most two because the fibers of $g$ over the
	curve $|\Gamma|$ are of dimension one. Thus $W$ is of pure dimension two,
	and no irreducible component of $W$ is contained in $Z_0$.

	Choose sufficiently small representatives of the irreducible components
	of $(W,z)$ such that for each of them the complement of $Z_0$ is
	connected. Each of these complements lies over $U$. So it is contained in
	one of the disjoint open and closed sets $\mathcal K_a$, and its closure
	is the whole component. The product charts along $C_i\setminus\{z\}$ show
	that each class $Q_a$ appears in this way, and that two irreducible
	components of $W$ that correspond to distinct classes can meet only at
	$z$. Indeed, near a point of $C_i\setminus\{z\}$ the preimage of $\Gamma$
	is the product of $\Gamma$ with a disc, and each of its points off the
	special fiber belongs to the set $\mathcal K_a$ with $i\in Q_a$. Hence
	$(W,z)$ is the union of two nonempty closed analytic subgerms $W'$ and
	$W''$, each of which is a union of irreducible components of $W$, such
	that
	\[
	 |W'|\cap|W''|=\{z\}.
	\]

	Set $A:=\mathcal O_{Z,z}$ and $I:=(h_1\circ g,\ldots,h_{k-1}\circ g)A$,
	where $I=0$ if $k=1$. The complex analytic local domain $A$ is excellent
	and Henselian. So its normalization, which is finite, is local, and its
	completion $\widehat A$ is reduced with a single branch. Hence $\widehat
	A$ is a domain of dimension $k+1$ (see \cite[\stackstag{0C2E}]{Stacks}).
	Because $I\widehat A$ is generated by at most $k-1$ elements, its
	cohomological dimension is at most $k-1$. Then by Grothendieck's
	connectedness theorem \cite[Expos\'e~XIII,
	Th\'eor\`eme~2.1]{GrothendieckSGA2} in the form for complete local rings
	(see \cite[\stackstag{0ECR}]{Stacks}) the punctured spectrum
	\[
	 \operatorname{Spec}(\widehat A/I\widehat A)\setminus\{\widehat{\mathfrak m}\}
	\]
	is connected. On the other hand, because completion is faithfully flat,
	the two closed subsets defined by $W'$ and $W''$ cover
	$\operatorname{Spec}(\widehat A/I\widehat A)$, each of them is of
	dimension two, and their intersection is supported at the closed point.
	So after the closed point is removed, they separate the punctured
	spectrum into two nonempty open and closed subsets, which is a
	contradiction. Hence $\ell=1$. Thus $F_t$ is nonempty and connected for
	each $t\in U$. Because $U$ is dense in $T$, by
	\Cref{lem:connected-specialization} the same holds for each $t\in T$.

	Finally, suppose $Z$ is normal. By
	\Cref{prop:curve-topological-fibration} the relative nonsmooth locus $S$
	of $g$ is finite over $T$. We claim that $g(S)$ is a proper subset of
	$T$. Indeed, suppose there exists an irreducible component $A'$ of $S$
	that dominates $T$. Then $A'$ is of dimension $k$. Because $Z$ is normal,
	we have $\dim\Sing Z\le k-1$. So a general point of $A'$ lies in
	$Z_{\mathrm{reg}}$ over $T_{\mathrm{reg}}$. Because the ground field is of
	characteristic zero, the differential of the finite dominant map $A'\to
	T$ is of rank $k$ at such a point. Hence the differential of $g$ is
	surjective there, which contradicts the definition of $S$. Replace
	$\Delta$ by $\Delta\cup g(S)$. Then the complement of $\Delta$ is still
	connected and dense, and the fibers over it are smooth and connected. Hence they
	are irreducible.
	\end{proof}

	Now we are in position to prove the main result of this subsection.

	\begin{theorem}[Connectedness and generic irreducibility over an irreducible base]\label{thm:analytic-higher-irreducible}
		Let $f:(X,x)\longrightarrow(Y,0)$ be a morphism of complex analytic
		germs. Assume $(Y,0)$ is reduced and irreducible of dimension
		$k\ge1$, $(X,x)$ is irreducible of dimension $k+q$ with $q\ge1$, each
		nonempty fiber of $f$ is of pure dimension $q$, and the special fiber
		$X_0=f^{-1}(0)$ is generically reduced along each of its irreducible
		components. Then for a sufficiently small representative $f:X\to T$
		the fiber $X_t$ is connected for each $t\in T$. Moreover, there exists
		a connected dense complex Zariski-open subset $U$ of $T$ such that
		the fiber $X_t$ is irreducible for each $t\in U$.
	\end{theorem}

	\begin{proof}
		Replace $X$ by $X_{\mathrm{red}}$. This does not change the underlying
		spaces of the fibers, and it preserves their generic reducedness.
		Suppose first that $Y$ is normal. Choose a normal representative $T$
		of $(Y,0)$. Denote by $\nu^{(0)}:(X^{(0)},x_0)\to(X,x)$ the
		normalization of $X$. Let $E$ be an irreducible component of
		$X^{(0)}_t$. Because $\nu^{(0)}$ is finite, by the dimension
		inequality we have
		\[
		q=\dim X^{(0)}-\dim T\le\dim E
		=\dim\nu^{(0)}(E)\le q.
		\]
		Let $p$ be a smooth point of the special fiber. By
		the argument with the implicit function theorem in the proof of
		\Cref{prop:curve-topological-fibration} we have the following isomorphism over
		$(Y,0)$:
		\[
		(X,p)\cong(Y,0)\times(\mathbb C^q,0).
		\]
		This product is normal because $Y$ is normal. Hence the normalization
		is an isomorphism at each such point. These points form a dense open
		subset of each irreducible component of $X_0$. Furthermore, each
		irreducible component of $X^{(0)}_0$ maps finitely onto an irreducible
		component of $X_0$ because both are of dimension $q$. Therefore,
		$X^{(0)}_0$ is generically reduced. Thus normalization preserves the
		purity of the dimension of the fibers and the generic reducedness of
		the special fiber. We use these arguments again after each hyperplane
		section of the source.

		\smallskip
		\noindent\emph{Step 1: Relative hyperplane sections.}
		Fix a relative embedding of $(X,x)$ in $\mathbb C^N\times Y$ and an
		embedding of $(Y,0)$ in $(\mathbb C^M,0)$. Denote by $\mathcal L$ the
		full system of ambient affine linear forms that vanish at $x$. Choose general
		$L_1,\ldots,L_q\in\mathcal L$, and denote their pullbacks by $L_i$ as
		well. Set
		\[
		\begin{aligned}
		S_j&:=X^{(0)}\cap V(L_1,\ldots,L_j)
		&& (0\le j\le q),\\
		W_j&:=V_{X^{(j-1)}}(L_j),\qquad X^{(j)}:=W_j^\nu
		&& (1\le j\le q-1),
		\end{aligned}
		\]
		where $W_j^\nu$ is the normalization of $W_j$.
		Here $S_0=X^{(0)}$ and $\pi_0=\mathrm{id}$. By induction on $j$ there 
		are finite surjective maps $\pi_j:X^{(j)}\to S_j$ for $j\le q-1$. We 
		show by induction on $j$ that $X^{(j)}$ has a single point $x_j$ over 
		$x$, and that the germ of $X^{(j)}$ at $x_j$ is normal and 
		irreducible. For $j=0$ this holds because $(X,x)$ is reduced and 
		irreducible. Suppose it holds for $j-1$. Suppose, in addition, the 
		fibers of $X^{(j-1)}$ are of pure dimension $r:=q-j+1\ge2$, and its 
		special fiber is generically reduced. Because $X^{(j-1)}$ is finite 
		over $X$ and $x_{j-1}$ is its only point over $x$, the ideal generated 
		by the pullback of $\mathcal L$ is primary to the maximal ideal at 
		$x_{j-1}$, i.e.\ 
		$\sqrt{(\mathcal L)\cO_{X^{(j-1)},x_{j-1}}}=\mathfrak m_{X^{(j-1)},x_{j-1}}$. 
		Because $\dim X^{(j-1)}=k+r\ge3$, \Cref{thm:flenner}\ref{flenner-ii} 
		applies to this system. So the germ of $W_j$ at $x_{j-1}$ is reduced 
		and irreducible. Hence its normalization $X^{(j)}$ has a single point 
		$x_j$ over $x_{j-1}$, and the germ of $X^{(j)}$ at $x_j$ is normal 
		and irreducible. Choose $L_j$ so that, in addition, it is
		transverse to the locus where the special fiber is smooth, and it
		cuts the nonsmooth locus of the special fiber properly. Then
		$\dim(W_j)_0=r-1$ and
		$\dim\bigl((W_j)_0\setminus\Reg((W_j)_0)\bigr)\le r-2$. The set of points $y\in W_j$ at which the fiber of $W_j$ over $T$ 
		through $y$ is of dimension at least $r$ is closed, and it does not
		contain $x_{j-1}$. So, after $W_j$ is replaced by a
		smaller representative, by upper semicontinuity and the principal
		ideal theorem we get $\dim D=r-1$ for each irreducible component $D$
		of $(W_j)_t$. Thus the argument with the normalization from above
		applies to $W_j$. Therefore, for each $0\le j\le q-1$ the space
		$X^{(j)}$ is normal and irreducible of dimension $k+q-j$, its fibers
		$X^{(j)}_t$ are of pure dimension $q-j$, and its special fiber
		$X^{(j)}_0$ is generically reduced. All choices are made successively
		in the finitely many open sets of the original system $\mathcal L$
		given by the required Bertini conditions.

		\smallskip
		\noindent\emph{Step 2: A common representative and the family of curves.}
		Set $f^{(0)}:=f\circ\nu^{(0)}$. Apply
		\Cref{prop:relative-component-survival} to $f^{(0)}:X^{(0)}\to T$ with
		$r=q$, $a=q-1$, and with the linear forms pulled back from $X$ by the
		finite morphism $\nu^{(0)}$. Its hypotheses hold by the argument with
		the normalization from above. Impose its open conditions
		simultaneously with those of Step~1, and complete the flag so that
		$\Phi_X:=(f,L_1,\ldots,L_q)$ is finite. Here we use that if the fiber
		of $\Phi_X\circ\nu^{(0)}$ over the origin is isolated, then so is the
		fiber of $\Phi_X$ because $\nu^{(0)}$ is finite and surjective.

		Choose a finite representative $\Phi_X:X\to T\times P$, where
		$P\subset\mathbb C^q_{v_1,\ldots,v_q}$ is a polydisc. Set
		$P_j:=P\cap V(v_1,\ldots,v_j)$, $\Phi_0:=\Phi_X\circ\nu^{(0)}$ and
		$S_j:=\Phi_0^{-1}(T\times P_j)$, where $P_0=P$. Represent each
		normalization and each section by the full preimage of the
		corresponding representative. All the replacements of germs by
		smaller representatives in Step~1 can be done simultaneously. Indeed,
		for a finite map the image of the closed complement of a neighborhood
		of its fiber over the origin is closed, and it does not contain the
		origin. Replace $T\times P$ by a smaller neighborhood of the origin
		accordingly, and keep $P$ fixed from now on. On this common
		representative \Cref{prop:relative-component-survival} gives its three
		conclusions for $X^{(0)}_t$ and $(S_{q-1})_t$ with exceptional set
		$\Delta_{\mathrm{comp}}$. If $q=1$, set
		$\Delta_{\mathrm{comp}}:=\varnothing$.

		We get finite surjective maps
		$X^{(j)}\xrightarrow{\pi_j}S_j\longrightarrow T\times P_j$. Set
		$\mathcal Z:=X^{(q-1)}$, $z:=x_{q-1}$, $\pi:=\pi_{q-1}$, $F:=S_q$ and
		$\widetilde F:=\pi^{-1}(F)$. Then $F$ and $\widetilde F$ are finite
		over $T$, and their fibers over $0$ are supported at $x_0$ and $z$,
		respectively. If $q=1$, then $\mathcal Z=X^{(0)}$ and
		$\pi=\mathrm{id}$.

		Apply \Cref{lem:normal-base-curve} to $\mathcal Z\to T$, and choose
		its representative $Z:=\mathcal Z\cap(\mathbb B_\epsilon\times T)$
		inside the fixed finite representative. Because $\widetilde F$ is
		finite over $T$ and $|\widetilde F_0|=\{z\}$, after $T$ is replaced by
		a smaller representative we have $\widetilde F_t\subset Z_t$ for each
		$t\in T$. Each irreducible component of the curve $\mathcal Z_t$ maps
		finitely onto the one-dimensional polydisc $P_{q-1}$. So it meets the
		fiber over the origin of $P_{q-1}$, which is $\widetilde F_t$, and
		hence it meets $Z_t$. Thus $Z_t$ is open in $\mathcal Z_t$, and it
		meets each irreducible component of $\mathcal Z_t$. Therefore, if
		$Z_t$ is irreducible, then so is $\mathcal Z_t$. Similarly, if $Z_t$
		is connected, then so is $\mathcal Z_t$, because each irreducible
		component of $\mathcal Z_t$ is connected and meets $Z_t$. Finally,
		$(S_{q-1})_t=\pi(\mathcal Z_t)$ is irreducible, respectively
		connected, if $\mathcal Z_t$ is, because $\pi$ is finite and
		surjective.

		\smallskip
		\noindent\emph{Step 3: Irreducibility over the open subset.}
		Denote by $\Delta_{\mathrm{top}}$ the exceptional analytic subset of
		$T$ from \Cref{lem:normal-base-curve}, and set
		$U:=T\setminus(\Delta_{\mathrm{top}}\cup\Delta_{\mathrm{comp}})$.
		Because $T$ is normal and irreducible, $U$ is a connected dense
		complex Zariski-open subset of $T$. Let $t\in U$. Then the curve $Z_t$
		is smooth and irreducible. So by Step~2 $(S_{q-1})_t$ is irreducible,
		and then by \Cref{prop:relative-component-survival}\textup{(ii)}
		$X^{(0)}_t$ is irreducible. Hence $X_t$ is irreducible because it is
		the image of $X^{(0)}_t$ under a finite surjective map.

		\smallskip
		\noindent\emph{Step 4: Connectedness for each parameter.}
		By \Cref{lem:normal-base-curve} $Z_t$ is connected for each $t\in T$.
		Note that this holds even if the special curve has embedded
		nilpotents at $z$. Then by Step~2 $(S_{q-1})_t$ is connected. So by
		Proposition~\ref{prop:relative-component-survival}\textup{(iii)}
		$X^{(0)}_t$ is connected, and hence so is its image $X_t$. This
		proves the theorem when the base is normal, on the common finite
		representatives fixed in Step~2.

		\smallskip
		\noindent\emph{Step 5: A reduced irreducible base.}
		Denote by $\mu:(\widetilde Y,\widetilde 0)\to(Y,0)$ and
		$\nu:(\widetilde X,\widetilde x)\to(X,x)$ the normalizations of $Y$
		and $X$. Each of them has a single point over the distinguished point
		because the germs $(Y,0)$ and $(X,x)$ are reduced and irreducible.
		Because $f\circ\nu$ is dominant, it factors through a morphism
		$\widetilde f:\widetilde X\to\widetilde Y$ with $\mu\circ\widetilde
		f=f\circ\nu$. Each irreducible component of a fiber of $\widetilde f$
		is of dimension at least $q$ by the dimension inequality, and of
		dimension at most $q$ because $\nu$ is finite. So the fibers of
		$\widetilde f$ are of pure dimension $q$.

		Let $p$ be a smooth point of the scheme $X_0$. Then the normalization
		of the product $(X,p)\cong(Y,0)\times(\mathbb C^q,0)$ is $(\widetilde
		Y,\widetilde 0)\times(\mathbb C^q,0)$ over $\widetilde Y$. Each
		irreducible component of $\widetilde X_{\widetilde 0}$ maps onto an
		irreducible component of $X_0$ because both are of dimension $q$ and
		$\nu$ is finite. Thus the special fiber of $\widetilde f$ is
		generically reduced. Hence the case of a normal base applies to
		$\widetilde f$.

		To get compatible representatives we cut $\widetilde X$ by the
		pullbacks of general ambient linear forms on $X$. Because $\nu$ is
		finite, the full system of these forms generates an ideal on
		$\widetilde X$ which is primary to the maximal ideal. So the Bertini
		conditions of Step~1 are still available. For the same system the
		last assertion of \Cref{prop:relative-component-survival} gives the
		conditions on the components used in Step~2. Note that it does not
		require $\nu$ to be a morphism over $\widetilde Y$. Choose
		$L_1,\ldots,L_q$ so that, in addition, $\Phi:=(f,L_1,\ldots,L_q)$ is
		finite. Then the induced map
		\[
		\widetilde\Phi:=(\widetilde f,L_1\circ\nu,\ldots,L_q\circ\nu):
		\widetilde X\longrightarrow\widetilde Y\times\mathbb C^q
		\]
		is finite. Indeed, its composition with the finite map
		$\mu\times\mathrm{id}$ is $\Phi\circ\nu$, and a module that is finite
		over the ring of the smaller target is finite over the ring of the
		intermediate target, too. After all germs are replaced by
		sufficiently small representatives, because $\mu$ is finite, we can
		choose $T$ so that $\mu^{-1}(T)$ is contained in the chosen
		representative of the normalized base. Keep the polydisc $P$ fixed,
		and take full preimages. Then $\widetilde X=\nu^{-1}(X)$, where
		$X=\Phi^{-1}(T\times P)$, and the conclusions that we already proved
		hold for the fibers of $\widetilde f$ on these representatives.

		Choose a smooth point $p$ of $X_0$ in this representative. Because
		$f$ is a product projection near $p$, there is a section $s:T\to X$
		of $f$ through $p$. Similarly, after $T$ is replaced by a smaller
		representative, the normalized product gives a section $\widetilde
		s:\mu^{-1}(T)\to\widetilde X$ of $\widetilde f$ with
		$\nu\circ\widetilde s=s\circ\mu$. For each $t\in T$ we have
		\[
		X_t=\bigcup_{\widetilde t\in\mu^{-1}(t)}
		\nu\bigl(\widetilde X_{\widetilde t}\bigr).
		\]
		Each member of this finite union is connected and contains $s(t)$.
		Hence $X_t$ is connected. Finally, denote by $\widetilde\Delta$ the
		exceptional analytic subset for the irreducibility of the generic
		fibers of $\widetilde f$. Because $\mu$ is finite, the union of
		$\mu(\widetilde\Delta)$ and the nonnormal locus of $T$ is a proper
		closed analytic subset of $T$. Its complement $U$ is connected and
		dense, and $\mu$ is an isomorphism over $U$. So for each $t\in U$ the fiber
		$X_t$ is the image under a finite surjective map of a single
		irreducible fiber of $\widetilde f$. Therefore, $X_t$ is irreducible
		for each $t\in U$.
	\end{proof}

	\begin{remark}[The smooth two-parameter pencil]\label{rem:smooth-pencil}
	Let $f=(u,v):(X,x)\to(\mathbb C^2,0)$ be a morphism of complex analytic
	germs. Assume $X$ is normal and irreducible of dimension $n$, and the
	scheme-theoretic fiber $X_0$ is of dimension $n-2$ and generically
	reduced along each of its irreducible components. Set $D_s:=V_X(v-su)$
	for $s\in\mathbb C$. We claim that if $n\ge3$, then the germ $D_s$ is
	reduced and irreducible for all but finitely many $s$.

	Indeed, set $A:=\mathcal O_{X,x}$ and $h_s:=v-su$. By
	\Cref{thm:flenner}\ref{flenner-i} $A/h_sA$ is normal off $X_0$ for all
	but finitely many $s$. Because $A$ satisfies $(S_2)$ and $h_s\ne0$, the
	quotient $A/h_sA$ satisfies $(S_1)$. Each irreducible component of $D_s$
	is of dimension $n-1$, whereas $\dim X_0=n-2$. So the minimal primes of
	$A/h_sA$ do not contain $(u,v)$. Thus $A/h_sA$ is generically reduced,
	and hence it is reduced. By the principal ideal theorem the special
	fiber $X_0$ is of pure dimension $n-2$, and its nonsmooth locus is of
	dimension at most $n-3$. By the argument in the proof of
	\Cref{prop:curve-topological-fibration} $f$ is locally a product at each
	smooth point of $X_0$. So $D_s$ is smooth at each such point. Because
	$D_s$ is normal off $X_0$, too, two unions of irreducible components of
	$D_s$ with no irreducible component in common can meet only in the
	nonsmooth locus of $X_0$.

	As in the proof of \Cref{lem:normal-base-curve} the completion $\widehat
	A$ is a domain of dimension $n$. The cohomological dimension of the
	principal ideal $h_s\widehat A$ is at most one. Suppose the set of
	irreducible components of $D_s$ is partitioned into two nonempty unions.
	Then by Grothendieck's connectedness theorem
	\cite[\stackstag{0ECR}]{Stacks} the intersection of the two unions is of
	dimension at least $n-2$. Here we use that completion preserves the
	dimensions of the two unions and of their intersection, and that the
	complements of the intersection in the two unions remain nonempty and
	disjoint. But this contradicts the bound on the dimension from above. So
	$D_s$ is irreducible.

	Because $\dim D_s=n-1>\dim X_0=n-2$, the map $u:D_s\to\mathbb C$ is
	active. Its special fiber is $X_0$. So by
	Theorem~\ref{thm:BGH}\textup{(1)} the fibers of $u$ over the points close
	enough to $0$ and different from $0$ are irreducible. Finally, suppose
	$n=2$. Then the fiber $X_0$ is of dimension zero and it is reduced. So
	$(u,v)=\mathfrak m_{X,x}$. Hence $X$ is smooth, $(u,v)$ are local
	coordinates, and each $D_s$ is smooth.
	\end{remark}

	\begin{example}\label{ex:mixed-special-fiber}
		By \Cref{thm:BGH}, for a family over a curve with irreducible total
		space the nearby fiber is irreducible provided the special fiber has a
		reduced point. Over a base of dimension at least two the hypothesis in
		\Cref{thm:analytic-higher-irreducible} that the special fiber is
		generically reduced along \emph{each} of its irreducible components
		cannot be replaced in general by the existence of one such component,
		even if we ask for connectedness only. Consider
		\[
		f:(\mathbb C^3_{x,y,z},0)\longrightarrow(\mathbb C^2_{a,b},0),
		\qquad f(x,y,z)=(x^2z,y^2-x^2).
		\]
		The source is smooth and irreducible. Each fiber of $f$ is a complete
		intersection of pure dimension one. Indeed, $x^2z-a$ is a
		nonzerodivisor, and $y^2-x^2-b$ is monic in $y$ modulo the first
		equation. Thus $f$ is flat by miracle flatness. The support of the
		scheme-theoretic special fiber $X_0=V(x^2z,y^2-x^2)$ has three
		irreducible components: $C_0:=V(x,y)$, $C_+:=V(z,y-x)$ and
		$C_-:=V(z,y+x)$. At the generic point of $C_+$ both $x$ and $y+x$ are
		units. So the ideal of the special fiber becomes $(z,y-x)$. Similarly,
		at the generic point of $C_-$ it becomes $(z,y+x)$. Thus $X_0$ is
		generically reduced along $C_+$ and $C_-$, i.e.\ both are of
		multiplicity one. But at the generic point of $C_0$ the function $z$
		is a unit, and the ideal becomes $(x^2,y^2)$. The corresponding
		Artinian local ring is of length four with basis $1,x,y,xy$ over the
		residue field. Hence $C_0$ is of multiplicity four, and $X_0$ is not
		generically reduced along $C_0$.

		Let $\Omega\subset\mathbb C^3$ be a bounded open neighborhood of the
		origin in the source, and let $T$ be a sufficiently small connected
		neighborhood of the origin in the base. Set
		$F_{a,b}:=\Omega\cap f^{-1}(a,b)$. Choose $\rho>0$ such that
		$|z|<\rho$ on $\Omega$, and choose $c>0$ such that $c\rho<1/2$. For
		small $\delta>0$ consider the nonempty subset $V:=\{(a,b):0<|a|<\delta,\
		|b|<c|a|\}$ of $T$, which is open in the Euclidean topology. For
		$(a,b)\in V$ set $s:=b/a$. The branch $h_s(z)=\sqrt{1+sz}$ with
		$h_s(0)=1$ is holomorphic and nowhere zero for $|z|<\rho$. Because
		$x^2z=a\ne0$, we have $x\ne0$ on $F_{a,b}$. So the equations of the
		fiber give the continuous function
		\[
		F_{a,b}\longrightarrow\{1,-1\},\qquad
		(x,y,z)\longmapsto\frac{y}{x h_s(z)}.
		\]
		Both values are attained for each sufficiently small $\delta$,
		uniformly on $V$. Indeed, fix a small $z_0\ne0$ with
		$(0,0,z_0)\in\Omega$, and consider the points with $x^2=a/z_0$,
		$z=z_0$ and $y=\pm xh_s(z_0)$. As $a\to0$ these points approach
		$(0,0,z_0)$ uniformly for $|s|<c$. Hence they lie in $\Omega$. Thus
		the preimages of $1$ and $-1$ give a separation of $F_{a,b}$ into two
		nonempty open and closed subsets. Therefore, each fiber over $V$ is
		disconnected.

		A proper closed complex analytic subset of $T$ has empty interior in
		the Euclidean topology. So each nonempty complex Zariski-open subset
		of $T$ meets $V$. Thus there is no such subset over which all fibers
		are connected. This holds for each bounded open representative of the
		source, although $X_0$ is generically reduced along two of its
		irreducible components. The difference with the one-parameter theorem
		can be seen on a line $b=sa$ in the base, too. Its preimage is
		\[
		f^{-1}(b=sa)=V\bigl(y^2-x^2(1+sz)\bigr)
		=V\bigl((y-x\sqrt{1+sz})(y+x\sqrt{1+sz})\bigr).
		\]
		For each fixed $s$ this germ has two distinct irreducible components
		of dimension two through $0$. So the restriction of $f$ to a general
		line in the base has a reducible total space. The two components meet
		along $C_0$, where the special fiber is not reduced. Thus the
		criterion for irreducible total spaces over a curve does not apply to
		this restriction. Finally, taking the product of $f$ with the
		identity of $\mathbb C^{k-2}$ we get the same phenomenon for each
		$k>2$. Indeed, the multiplicities of the irreducible components of
		the special fiber remain $1,1,4$, and the separation from above holds
		over the product of $V$ with a small polydisc in the additional
		parameters.
	\end{example}
	\begin{example}\label{ex:reducible-locus}
		The conclusion of \Cref{thm:analytic-higher-irreducible} cannot be
		improved to the irreducibility of each nearby fiber. Consider
		$X:=\{xy=zw\}\subset(\mathbb C^4,0)$ and $f:=(x,y): (X,0) \rightarrow
		(\mathbb C^2,0)$. Because $X$ is a hypersurface of dimension three
		with an isolated singularity, it is normal. In particular, it is
		irreducible. The fiber of $f$ over $(a,b)$ is the curve $\{x=a,\ y=b,\
		zw=ab\}$ in the $(z,w)$-plane. So the fibers are of pure dimension
		one. The special fiber $\{zw=0\}$ is the reduced union of the two
		coordinate axes. So the hypotheses of the theorem hold. In the
		polydisc $|z|,|w|<\epsilon$ the fiber over $(a,b)$ with
		$0<|ab|<\epsilon^2$ is, in the coordinate $z$, the annulus
		$|ab|/\epsilon<|z|<\epsilon$. Hence it is connected and irreducible.
		But for $ab=0$ the fiber is the union of the two discs $\{z=0\}$ and
		$\{w=0\}$. Hence it is connected but reducible.
	\end{example}
    \subsection{The reducible one-parameter case}\label{subsec:reducible-one-param}
	In this subsection we prove Theorem~\ref{thm:BGH}\textup{(2)}. The main
	tool is an intersection lemma due to Greuel.

	\subsubsection{Greuel's intersection lemma}\label{subsec:greuel-intersection}

	\begin{lemma}[Greuel's intersection lemma]\label{prop:greuel}
		Let $f:(X,y)\to(\mathbb C,0)$ be a morphism of complex analytic germs.
		Suppose $(X,y)=(X^1,y)\cup(X^2,y)$ is the union of two reduced
		analytic subgerms. Assume $f$ and its restrictions to $X^1$ and $X^2$
		are flat, and the special fiber $X_0$ of the whole family is reduced
		at $y$. Then the restriction of $f$ to the scheme-theoretic
		intersection $(X^1\cap X^2,y)$ is flat. In particular, for a
		sufficiently small representative $X^1_t\cap X^2_t\ne\varnothing$ for
		each sufficiently small $t$. Furthermore, if the general fibers
		$X^1_t$ and $X^2_t$ are connected, then so is the general fiber $X_t$.
	\end{lemma}

	\begin{proof}
		Let's recall Greuel's proof (see \cite[proof of Proposition~8.3,
		pp.~259--260]{Greuel2017}). Let $R$ be the local ring of a smooth
		ambient germ, and let $I_1$ and $I_2$ be the ideals of the two
		subgerms in $R$. Set $I:=I_1\cap I_2$. We denote by $f$ a lift of $f$
		to $R$, too. By the Mayer--Vietoris sequence and the snake lemma the
		kernel of the multiplication by $f$ on $R/(I_1+I_2)$ is isomorphic to
		$\bigl((I_1+(f))\cap(I_2+(f))\bigr)/(I+(f))$. The ideal
		$(I_1+(f))\cap(I_2+(f))$ contains $I+(f)$, and it has the same
		radical. But $I+(f)$ is radical because $X_0$ is reduced. Thus the
		kernel vanishes. So the ring of the intersection is torsion-free over
		$\mathbb C\{t\}$, and hence it is flat. Because a flat holomorphic map
		is open, the two fibers meet near $y$ for each sufficiently small
		parameter. Finally, if both fibers are connected, then so is their
		union.
	\end{proof}

	\subsubsection{Connectedness in the reducible one-parameter case}\label{subsec:proof-BGH2}

	\begin{proof}[Proof of Theorem~\ref{thm:BGH}\textup{(2)}]
		By the hypotheses of Theorem~\ref{thm:BGH} $X$ is reduced and all of 
		its irreducible components are active. So by \Cref{lem:flat} each 
		union of irreducible components of $X$ is flat over the base at each 
		point of $X_0$ close enough to $x$. Let $X=X^1\cup\cdots\cup X^r$ be 
		the decomposition of $X$ into irreducible components. Because $X$ is 
		reducible and $G(f)$ is connected, each vertex of $G(f)$ lies on an 
		edge. Hence for each $i$ there is a point $y\in X^i\cap\Red(X_0)$ 
		arbitrarily close to $x$.
		
		First we show that the general fiber $X^i_t$ is connected for each 
		$i$. Fix $i$ and a point $y$ as above. Let $C$ be an irreducible 
		component of the germ $((X^i)_0,y)$. We claim that $(X^i)_0$ is 
		reduced at a general point of $C$. Indeed, denote by $X'$ the union 
		of the irreducible components of $X$ different from $X^i$. Suppose 
		$C\subset X'$. Because $f$ is a nonzerodivisor on $\cO_{X^i,y}$, we 
		have $\dim C=\dim X^i-1$. Because $X^i$ is irreducible and it is not 
		contained in $X'$, the intersection $X^i\cap X'$ is nowhere dense in 
		$X^i$. So it is of dimension at most $\dim X^i-1$ at $y$. Hence $C$ 
		is an irreducible component of the germ $(X^i\cap X',y)$. Apply 
		\Cref{prop:greuel} to the decomposition $(X,y)=(X^i,y)\cup(X',y)$. 
		Because $X_0$ is reduced at $y$, we get that the restriction of $f$ 
		to the scheme-theoretic intersection $(X^i\cap X',y)$ is flat, i.e.\ 
		$f$ is a nonzerodivisor on its local ring. But $f$ vanishes on $C$. 
		So $f$ is contained in a minimal prime of this ring. Hence $f$ is a 
		zerodivisor, which is a contradiction. Thus $C$ is not contained in 
		$X'$. So a general point 
		$c$ of $C$ does not lie in $X'$. Then $X=X^i$ near $c$, and hence 
		$(X^i)_0=X_0$ near $c$. But $\Red(X_0)$ is open in $X_0$, and it 
		contains $y$. So $(X^i)_0$ is reduced at each general point of $C$ 
		close enough to $y$, which proves the claim. Because $y$ is 
		arbitrarily close to $x$, we get that 
		$\Red((X^i)_0)\ne\varnothing$ as germs at $x$. So by 
		Theorem~\ref{thm:BGH}\textup{(1)} applied to $f|_{X^i}$ the general 
		fiber $X^i_t$ is irreducible. In particular, it is connected.

		Let $\{1,\ldots,r\}=A\amalg B$ be a partition into two nonempty sets.
		Set $X_A:=\bigcup_{i\in A}X^i$ and $X_B:=\bigcup_{j\in B}X^j$. Because
		the original graph $G(f)$ is connected, it has an edge that joins
		$X^i$ and $X^j$ for some $i\in A$ and $j\in B$. Inside the fixed
		representative choose a corresponding point $y\in X^i\cap
		X^j\cap\Red(X_0)$. Then $y\in X_A\cap X_B\cap\Red(X_0)$. The two
		reduced unions $X_A$ and $X_B$ are flat over the base because all of
		their irreducible components are active. Apply \Cref{prop:greuel} to
		the decomposition $X=X_A\cup X_B$. Note that the lemma uses the
		reducedness at $y$ of the special fiber of the whole $X$, and that it
		does not require $(X_A)_t$ or $(X_B)_t$ to be connected. We get that
		there exists $\delta_{A,B}>0$ such that
		$(X_A)_t\cap(X_B)_t\ne\varnothing$ for each $t$ with
		$0<|t|<\delta_{A,B}$.

		There are finitely many such partitions. So after the parameter disc
		is replaced by a smaller one, these intersections are nonempty for
		each partition and each nonzero parameter, and each $X^i_t$ is
		connected. Suppose $X_t$ is disconnected. Consider a separation of
		$X_t$ into two nonempty open and closed subsets. Each $X^i_t$ is
		connected. So it is contained in one of them. Because the $X^i_t$
		cover $X_t$, we get a partition $A\amalg B$ with
		$(X_A)_t\cap(X_B)_t=\varnothing$, which is a contradiction. Thus $X_t$ 
		is connected.
	\end{proof}

	\begin{remark}[Comparison with Greuel's proof]\label{rem:BGH-proof-comparison}
		Theorem~\ref{thm:BGH} is due to Bobadilla, Greuel and Hamm, and
		\Cref{prop:greuel} is due to Greuel (see \cite[Theorem~8.2 and
		Proposition~8.3]{Greuel2017}). In the irreducible case Greuel uses a
		cyclic base change to trivialize the monodromy, and he shows that the
		resulting total space is irreducible. In our proof the same
		obstruction is expressed by the identity $f\circ\nu=s^r$, and a
		component of multiplicity one forces $r=1$. The extraction of the root
		is already given by Hamm's weak Stein factorization
		\cite[Theorem~2.1]{Hamm2020}, and his alternative proof of
		Theorem~1.1 uses the divisibility of the multiplicities. Furthermore,
		his criteria for connectedness allow one to remove an analytic subset
		and to assume that the multiplicities of suitable components are
		coprime (see \cite[Theorems~1.1 and~1.2]{Hamm2020}).

		In the reducible case Greuel removes a leaf of a spanning tree, and
		he applies induction to the union of the remaining components.
		However, the reduced intersection graph of this union need not be the
		graph obtained by removing the corresponding vertex, because the
		scheme-theoretic special fiber can lose its reducedness. The argument
		with the partitions from above repairs this step. We apply Greuel's
		lemma to $X=X_A\cup X_B$ for each partition. So we always work with
		the special fiber of the whole family.
	\end{remark}

	\begin{corollary}[Greuel, active form]\label{cor:reduced-special}
		Assume $X$ is reduced, no irreducible component of $X$ is contained in
		$X_0$, and $(X_0,x)$ is reduced. Then the Milnor fiber of $f$ is
		connected.
	\end{corollary}

	\begin{proof}
		After the representative is replaced by a smaller one, $X_0$ is
		reduced. Suppose $X$ is irreducible. Then
		$\operatorname{Red}(X_0)\neq\varnothing$. So by
		Theorem~\ref{thm:BGH}\textup{(1)} the Milnor fiber is irreducible,
		and hence it is connected. Suppose $X$ is reducible. Each irreducible
		component of the germ $(X,x)$ contains $x$, and by hypothesis all of
		them are active. Hence $x\in X^i\cap X^j\cap\Red(X_0)$ for each two
		irreducible components $X^i$ and $X^j$ of $X$. Thus $G(f)$ is a
		complete graph. In particular, it is connected. So
		Theorem~\ref{thm:BGH}\textup{(2)} applies.
	\end{proof}

	\subsection{Curve restrictions and the choice of radius}\label{subsec:curve-radius}
	Suppose $f:(X,x)\to(Y,0)$ is flat and the scheme-theoretic special fiber
	$X_0$ is reduced. Let $\gamma:(\mathbb C,0)\to(Y,0)$ be a nonconstant
	holomorphic germ. Then the base change $g_\gamma:X\times_Y(\mathbb
	C,0)\to(\mathbb C,0)$ of $f$ along $\gamma$ is flat with the same special
	fiber. Its total space is reduced. Indeed, the parameter $t$ is a
	nonzerodivisor. So a nilpotent element is divisible by each power of $t$,
	and hence it vanishes by Krull's intersection theorem. Furthermore, no
	irreducible component of the total space is vertical. Thus
	\Cref{cor:reduced-special} applies, and the Milnor fiber of $g_\gamma$ is
	connected.

	However, one has to be careful with the radius. In a relative embedding
	set $F(y,r):=X\cap(\mathbb B_r\times\{y\})$. For each $\gamma$, by L\^e's fibration
	theorem \cite{Le1977} and \Cref{cor:reduced-special} there exists
	$\rho_\gamma>0$ such that for each $0<r<\rho_\gamma$ there exists
	$\delta_{\gamma,r}>0$ with
	\[
		F(\gamma(t),r)\ \ \  \text{connected} \ \ (0<|t|<\delta_{\gamma,r}).
	\]
	But this does not identify the Milnor fiber of $g_\gamma$ with
	$F(\gamma(t),\epsilon)$, where the radius $\epsilon$ is fixed before
	$\gamma$ is chosen.

	Thus the following argument is not enough to prove that the fibers in a
	fixed ball are connected: select an arc in a stratum of the subanalytic
	partition of \Cref{thm:finite-embedded-types}\textup{(i)} for a fixed
	radius, and complexify it. Indeed, the connected fiber given by the
	one-parameter theorem may lie in a smaller ball, and it may miss other
	connected components of $F(\gamma(t),\epsilon)$. Selecting finitely many
	curves does not resolve this issue either, because replacing the radius
	by a smaller one afterwards changes the fibers and the partition.

	In the argument for isolated singularities below we use the control of
	the boundary from \Cref{prop:curve-topological-fibration} to ensure that
	the chosen ball is a good representative for the restriction to the
	curve, too. Then the connectedness of the fibers over this curve
	propagates over the connected set over which the family is locally
	trivial. Finally, by \Cref{lem:connected-specialization} we get
	connectedness for each parameter in the same fixed ball.

	\subsubsection{Families of reduced isolated singularities}\label{subsec:isolated-family}
	Suppose the special fiber is reduced with an isolated singularity. Then
	using the fibration theorem of \Cref{sec:fibration} and the
	specialization of connectedness we pass directly from the one-parameter
	theorem to each nearby fiber over a base of arbitrary dimension.

	\begin{corollary}[Families of reduced isolated singularities]\label{cor:isolated-family}
		Let $f:(X,x)\to(Y,0)$ be a morphism of complex analytic germs. Assume
		$(Y,0)$ is reduced and irreducible of dimension $k\ge1$, $X$ is
		reduced of pure dimension $k+q$ with $q\ge1$, each nonempty fiber of
		$f$ is of pure dimension $q$, and the special fiber $X_0$ is reduced
		and smooth off $x$. Choose $\mathbb B_\epsilon\times T$ as in
		\Cref{prop:curve-topological-fibration} applied to $f$ with $d=q$.
		Then, after $T$ is replaced by a smaller representative, the fiber
		$X_t\cap\mathbb B_\epsilon$ is connected for each $t\in T$.
	\end{corollary}
	\begin{proof}
		By \Cref{prop:curve-topological-fibration} there exist a
		representative $T$ of $(Y,0)$, a ball $\mathbb B_\epsilon$, and a
		proper closed analytic subset $\Delta\subsetneq T$ such that
		$U:=T\setminus\Delta$ is connected and the embedded fibers over $U$
		are homeomorphic. Choose the radius $\epsilon$ small enough so that
		each sphere $\mathbb S_r$ with $0<r\le\epsilon$ is transverse to the
		smooth part of the special fiber. By
		\Cref{thm:finite-embedded-types}\textup{(ii)} there exists a
		nonconstant holomorphic map $\gamma:(D,0)\to(T,0)$ from a disc such
		that $\gamma(D\setminus\{0\})\subset U$.

		Set $W:=X\times_T D$ and $Z:=W_{\mathrm{red}}$. The scheme-theoretic
		fiber $W_0$ is $X_0$. Let $p$ be a smooth point of $X_0$. By the
		argument in the proof of \Cref{prop:curve-topological-fibration} the
		germ $(X,p)\to(T,0)$ is isomorphic to the projection
		$(T,0)\times(\mathbb C^q,0)\to(T,0)$. So its pullback to $D$ is
		smooth, and it has no irreducible component contained in $\{s=0\}$,
		where $s$ is the coordinate on $D$. Thus the union of the irreducible
		components of $Z$ that are not contained in $Z_0$ contains the smooth
		locus of $X_0$, which is dense in $X_0$. But this union is closed.
		Hence it contains $X_0$. So if an irreducible component of $Z$ is
		contained in $Z_0$, then it is contained in the union of the
		remaining irreducible components of $Z$, which is impossible.
		Therefore, all irreducible components of $Z$ are active.

		The fiber $Z_0$ is a closed analytic subspace of the reduced space
		$W_0=X_0$ with the same support. So its ideal in $\cO_{X_0}$ consists
		of nilpotent elements, and hence it is zero. Thus $Z_0=X_0$ as
		analytic spaces. Then by \Cref{cor:reduced-special} the Milnor fiber
		of $Z\to D$ is connected.

		Next we show that the fibers are connected in the fixed ball $\mathbb
		B_\epsilon$. Choose a radius $0<r<\epsilon$ for which the fibers of
		$Z\to D$ in $\mathbb B_r$ over the points close enough to $0$ and
		different from $0$ are connected. On the part of the special fiber
		that lies in the compact annulus $r\le\lVert u\rVert\le\epsilon$ the
		morphism $Z\to D$ is smooth, and the radial function has no critical
		points on the fiber. Because the annulus is compact and these
		conditions are open, after $D$ is replaced by a smaller disc both
		hold on the part of each fiber that lies in the annulus. Integrating a
		vector field tangent to the fibers along which the radial function
		increases with unit speed we get in each fiber a collar between the
		two boundary spheres. So the inclusion of the fiber in the open ball
		of radius $r$ in the fiber in the open ball of radius $\epsilon$
		induces a bijection on connected components. Hence
		$X_{\gamma(s)}\cap\mathbb B_\epsilon$ is connected for each $s\ne0$
		close enough to $0$.

		Each fiber over $U$ is homeomorphic to one of these fibers. So it is
		nonempty and connected. Because $U$ is dense in $T$ in the Euclidean
		topology, by \Cref{lem:connected-specialization} the fiber
		$X_t\cap\mathbb B_\epsilon$ is connected for each $t\in T$.
	\end{proof}

	\subsection{The reduced intersection graph over an irreducible base}\label{subsec:reduced-intersection-connectivity}

	Throughout this subsection $f:(X,x)\to(Y,0)$ is a morphism of complex
	analytic germs such that $(Y,0)$ is reduced and irreducible of dimension
	$k\ge1$, $X$ is reduced of pure dimension $k+q$ with $q\ge1$, and each
	nonempty fiber of $f$ is of pure dimension $q$. Let $X=X^1\cup\cdots\cup
	X^r$ be the decomposition of $X$ into irreducible components. We equip
	each union of irreducible components of $X$ with its reduced structure
	and each fiber with its scheme-theoretic structure. First we show that
	for each partition of the set of irreducible components of $X$ the
	intersection of the two corresponding unions persists near each point of
	this intersection at which $X_0$ is reduced.

	\begin{lemma}[Persistence of intersections across a partition]\label{lem:partition-persistence}
	Preserve the setup from above. Let $\{1,\ldots,r\}=A\amalg B$ be a partition into two nonempty sets, and set
	\[
	        X_A:=\bigcup_{i\in A}X^i,\qquad
	        X_B:=\bigcup_{j\in B}X^j,\qquad
	        Z:=|X_A\cap X_B|.
	\]
	Let $y\in X_A\cap X_B\cap\Red(X_0)$. Then $f|_Z$ is open at $y$, i.e.\ for each neighborhood $U$ of $y$ in $X$ there exists a neighborhood $V$ of $0$ in $Y$ such that
	\[
	        (X_A)_t\cap(X_B)_t\cap U\neq\varnothing\qquad\text{for each }t\in V.
	\]
	\end{lemma}

	We break the proof of \Cref{lem:partition-persistence} into several
	parts. First we show that $f$ is open on each union of irreducible
	components of $X$. Then we study the reduced base change of $f$ along a
	curve in the base, and we apply Greuel's intersection lemma to it.
	Finally, we use the curve selection lemma to pass from curves to the
	whole base.

	\subsubsection{Openness of $f$ on the components}\label{subsec:component-openness}
	\begin{lemma}\label{lem:component-openness}
	Let $W$ be a nonempty reduced union of irreducible components of $X$.
	Then each nonempty fiber $W_t$ is of pure dimension $q$, and $f|_W$ is
	open at each point of $W\cap X_0$ close enough to $x$.
	\end{lemma}
	\begin{proof}
	The reduced space $W$ is of pure dimension $k+q$. Let $t$ be a point of
	the base. Choose a finite projection $(Y,t)\to(\mathbb C^k,0)$ whose
	fiber over $0$ is supported at $t$. The pullbacks to $W$ of its $k$
	coordinate functions cut out $W_t$ set-theoretically near this fiber. So
	by the principal ideal theorem each irreducible component of $W_t$ is of
	dimension at least $q$. But $W_t\subset X_t$, and by assumption the
	fibers of $f$ are of pure dimension $q$. Thus each nonempty fiber $W_t$
	is of pure dimension $q$.

	Let $p$ be a point of $W\cap X_0$ close enough to $x$. Choose $q$ linear
	forms $L_1,\ldots,L_q$ that vanish at $p$ such that their common zero set
	on $(W_0,p)$ is isolated. Then the fiber over the origin of the map germ
	\[
	        (f,L_1,\ldots,L_q):(W,p)\longrightarrow(Y,0)\times(\mathbb C^q,0)
	\]
	is isolated. So this germ is finite. Each irreducible component of its
	source is of dimension $k+q$. So the image of this component is an
	analytic subgerm of dimension $k+q$ of the target, which is irreducible.
	Hence the image is equal to the target. A finite surjective
	representative can be chosen inside each given neighborhood of $p$ in
	$W$. Projecting its image to $Y$ we get that $f|_W$ is open at $p$. In
	particular, each $X^i$ dominates $Y$. Furthermore, for each irreducible
	curve germ $\Gamma\subset(Y,0)$ each point of $W\cap X_0$ close enough to
	$x$ is a limit of points of $W$ that lie over $\Gamma\setminus\{0\}$.
	\end{proof}

	\subsubsection{Reduced base change along a curve}\label{subsec:reduced-curve-basechange}
	Let $\Gamma\subset(Y,0)$ be an irreducible curve germ through $0$, and let $\mu:\widetilde\Gamma\to\Gamma$ be its normalization. Then $\widetilde\Gamma$ is a smooth curve germ $(\mathbb C,0)$ with a single point over $0$, and $\mu$ is a homeomorphism of germs. Denote by $u$ a coordinate on $\widetilde\Gamma$. For a union $W$ of irreducible components of $X$ set
	\[
	        W_{\widetilde\Gamma}:=\bigl(W\times_Y\widetilde\Gamma\bigr)_{\mathrm{red}}.
	\]
	Denote by
	\[
	        g_W:W_{\widetilde\Gamma}\to\widetilde\Gamma,\qquad \rho_W:W_{\widetilde\Gamma}\to W\cap f^{-1}(\Gamma)
	\]
	the projections $(w,u)\mapsto u$ and $(w,u)\mapsto w$, respectively. The map $\rho_W$ is finite and surjective because it is obtained from the finite surjective map $\mu$ by base change followed by reduction. For $y\in W\cap X_0$ the only point of $W_{\widetilde\Gamma}$ over $y$ is $(y,0)$.

	\begin{lemma}\label{lem:reduced-curve-basechange}
	Let $y\in W\cap X_0$. The following holds.
	\begin{enumerate}[label=\textup{(\alph*)}]
	\item\label{curve-bc-a} No irreducible component of the germ
	$(W_{\widetilde\Gamma},(y,0))$ is contained in the special fiber
	$g_W^{-1}(0)$. So $u$ is a nonzerodivisor on
	$\cO_{W_{\widetilde\Gamma},(y,0)}$, and $g_W$ is flat at $(y,0)$.
	\item\label{curve-bc-b} Suppose $W=X$ and $X_0$ is reduced at $y$. Then
	the scheme-theoretic special fiber of $g_X$ at $(y,0)$ is canonically
	isomorphic to $(X_0,y)$.
	\item\label{curve-bc-c} Let $A\amalg B$ be a partition as in Lemma~\ref{lem:partition-persistence}. Then $X_{\widetilde\Gamma}=(X_A)_{\widetilde\Gamma}\cup(X_B)_{\widetilde\Gamma}$, and the map $\rho_X$ sends $|(X_A)_{\widetilde\Gamma}\cap(X_B)_{\widetilde\Gamma}|$ into $Z\cap f^{-1}(\Gamma)$, where $Z=|X_A\cap X_B|$, compatibly with $g_X$ and $f$.
	\end{enumerate}
	\end{lemma}
	\begin{proof}
	Consider \ref{curve-bc-a}. The points of $W_{\widetilde\Gamma}$ over
	$0\in\widetilde\Gamma$ are the points $(p,0)$ with $p\in W\cap X_0$. By
	\Cref{lem:component-openness} $p$ is the limit of a sequence of points
	$p_n\in W$ with $f(p_n)\in\Gamma\setminus\{0\}$. Because $\mu$ is a
	homeomorphism of germs, the points $(p_n,\mu^{-1}(f(p_n)))$ converge to
	$(p,0)$. Thus each point of the special fiber near $(y,0)$ lies in the
	closure of $W_{\widetilde\Gamma}\setminus g_W^{-1}(0)$. But this closure
	is the union of the irreducible components that are not contained in the
	special fiber. So no irreducible component is contained in the special
	fiber. Then as in \Cref{lem:flat} $u$ is a nonzerodivisor because the
	germ is reduced, and $g_W$ is flat because a torsion-free module over the
	discrete valuation ring $\mathbb C\{u\}$ is flat.

	Consider \ref{curve-bc-b}. Set $R:=\cO_{X\times_Y\widetilde\Gamma,(y,0)}$, and denote by $N:=\sqrt{(0)}$ the nilradical of $R$. By base change to the point $u=0$ we get
	\[
	        R/(u)\cong\cO_{X_0,y}.
	\]
	This ring is reduced by hypothesis. So the image of $N$ in $R/(u)$ vanishes, i.e.\ $N\subseteq(u)$. Hence
	\[
	        \cO_{X_{\widetilde\Gamma},(y,0)}/(u)
	        =R/(N+(u))\cong R/(u)\cong\cO_{X_0,y}.
	\]

	Consider \ref{curve-bc-c}. Set-theoretically we have
	$X\times_Y\widetilde\Gamma=(X_A\times_Y\widetilde\Gamma)\cup(X_B\times_Y\widetilde\Gamma)$.
	  Taking reduced structures we get the asserted union. Each point of the
	intersection of the two reduced subspaces maps to a point of $X_A\cap
	X_B\cap f^{-1}(\Gamma)$, and the projections of the fiber product satisfy
	$f\circ\rho_X=\mu\circ g_X$.
	\end{proof}

	\begin{remark}\label{rem:full-special-fiber}
	Note that part~\ref{curve-bc-b} is about the whole family. If $X_0$ is
	reduced at $y$, then the scheme-theoretic fiber $W_0$ of a union $W$ of
	irreducible components of $X$ need not be reduced. Furthermore, passing
	to the reduction of the pullback of $W$ to a curve can change its special
	fiber, as Example~\ref{ex:disappearing-pairwise-intersection} shows.
	Parts~\ref{curve-bc-a} and~\ref{curve-bc-c} do not require $W_0$ to be
	reduced.
	\end{remark}

	\subsubsection{Greuel's lemma along a curve}
	\begin{proposition}\label{prop:partition-curve}
	Preserve the setup of this subsection. Let $A\amalg B$ be a partition as in Lemma~\ref{lem:partition-persistence}, set $Z:=|X_A\cap X_B|$, and let $y\in X_A\cap X_B\cap\Red(X_0)$. Let $\Gamma\subset Y$ be an irreducible curve germ through $0$, and let $U$ be a neighborhood of $y$ in $X$. Then $f(Z\cap U)$ contains a neighborhood of $0$ in $\Gamma$.
	\end{proposition}
	\begin{proof}
	Consider $g:=g_X:X_{\widetilde\Gamma}\to\widetilde\Gamma$ at $(y,0)$ and the decomposition
	\[
	        X_{\widetilde\Gamma}=(X_A)_{\widetilde\Gamma}\cup(X_B)_{\widetilde\Gamma}
	\]
	from Lemma~\ref{lem:reduced-curve-basechange}\ref{curve-bc-c}. By
	Lemma~\ref{lem:reduced-curve-basechange}\ref{curve-bc-a} the germ
	$X_{\widetilde\Gamma}$ and the two subgerms are reduced, and none of
	their irreducible components is contained in the special fiber. So $g$
	and its restrictions to the two subgerms are flat. By
	Lemma~\ref{lem:reduced-curve-basechange}\ref{curve-bc-b} the special fiber
	of $g$ is $(X_0,y)$, which is reduced. Both subgerms contain $(y,0)$.
	Thus by \Cref{prop:greuel} the restriction of $g$ to their
	scheme-theoretic intersection is flat over $(\widetilde\Gamma,0)$. Note
	that this assertion of \Cref{prop:greuel} does not require the fibers of
	the two subgerms to be connected.

	Because a flat holomorphic map is open, the image under $g$ of
	\[
	        |(X_A)_{\widetilde\Gamma}\cap(X_B)_{\widetilde\Gamma}|\cap\rho_X^{-1}(U)
	\]
	contains a neighborhood $D$ of $0$ in $\widetilde\Gamma$. Then by Lemma~\ref{lem:reduced-curve-basechange}\ref{curve-bc-c} we get $\mu(D)\subseteq f(Z\cap U)$. But $\mu(D)$ is a neighborhood of $0$ in $\Gamma$ because $\mu$ is a homeomorphism of germs.
	\end{proof}

	\subsubsection{Curve selection and complexification}
	We use the curve selection lemma for subanalytic sets in the following form (see \cite[pp.~1581--1582 and 1589]{Lojasiewicz1993}). Let $S\subset\mathbb C^M$ be a set which is subanalytic near $0$ such that $0\in\overline{S\setminus\{0\}}$. Then there exists a nonconstant real analytic map $\gamma:(-\delta,\delta)\to\mathbb C^M$ such that $\gamma(0)=0$ and $\gamma((0,\delta))\subset S$. We use, in addition, the fact that the complement of a subanalytic set is subanalytic (see \cite[p.~1590]{Lojasiewicz1993}).

	Suppose $S$ is contained in a complex analytic germ $(Y,0)\subset(\mathbb
	C^M,0)$. The coordinates of $\gamma$ are given by convergent power
	series. So $\gamma$ extends to a holomorphic map germ $\Phi:(\mathbb
	C,0)\to(\mathbb C^M,0)$. Each holomorphic function that vanishes on $Y$
	vanishes at $\Phi(\tau)=\gamma(\tau)$ for each small positive real
	$\tau$. So by the identity theorem $\Phi(\mathbb C,0)\subset(Y,0)$.
	Because $\Phi$ is nonconstant, its fiber over $0$ is isolated. Then by
	the finite mapping theorem the image of $\Phi$ is an analytic curve germ
	$\Gamma\subset Y$. It is irreducible because the germ $(\mathbb C,0)$
	that parametrizes it is irreducible. Thus $\gamma(\tau)\in\Gamma$ for
	each sufficiently small positive $\tau$.

	\begin{proof}[Proof of \Cref{lem:partition-persistence}]
	Let $U$ be a neighborhood of $y$ in $X$. Choose a closed ambient ball $\overline{\mathbb B}_{\epsilon}(y)$ small enough so that $K:=X\cap\overline{\mathbb B}_{\epsilon}(y)$ is compact and is contained in $U$. Set
	\[
	        S:=f(Z\cap K)\subset Y.
	\]
	Then $S$ is a compact subanalytic subset of $Y$ that contains $0$ because it is the image of a compact semianalytic set under a real analytic map. We claim that $S$ contains a neighborhood of $0$ in $Y$.

	Suppose the contrary. Then $0\in\overline{Y\setminus S}$, and $Y\setminus S$ is subanalytic near $0$. So by the curve selection lemma there exists a nonconstant real analytic arc $\gamma:[0,\delta)\to Y$ with $\gamma(0)=0$ such that $\gamma(\tau)\notin S$ for $0<\tau<\delta$. As we showed above, the image of its complexification is an irreducible curve germ $\Gamma\subset Y$ through $0$ that contains $\gamma(\tau)$ for each sufficiently small positive $\tau$. Because $K$ is a neighborhood of $y$ in $X$, by Proposition~\ref{prop:partition-curve} the set $S=f(Z\cap K)$ contains a neighborhood $N$ of $0$ in $\Gamma$. But $\gamma(\tau)\to0$ as $\tau\to0$. So $\gamma(\tau)\in N\subset S$ for each sufficiently small positive $\tau$, which is a contradiction. Finally, choose an open neighborhood $V$ of $0$ in $Y$ contained in $S$. Then each $t\in V$ has a preimage in $Z\cap K\subseteq Z\cap U$.
	\end{proof}

	\subsubsection{Connectedness of each nearby fiber}

	Now we are in position to prove case \textup{(2)} of \Cref{thm:B}.

	\begin{theorem}[Reduced intersection graph criterion]\label{thm:CM-version}
			Let $f:(X,x)\to(Y,0)$ be a morphism of complex analytic germs.
			Assume $(Y,0)$ is reduced and irreducible of dimension $k\ge1$,
			$X$ is reduced of pure dimension $k+q$ with $q\ge1$, and each
			nonempty fiber of $f$ is of pure dimension $q$. Let
			$X=X^1\cup\cdots\cup X^r$ with $r\ge2$ be the decomposition of $X$
			into irreducible components. Assume that for each $i$ the
			scheme-theoretic special fiber $(X^i)_0$ is generically reduced
			along each of its irreducible components. Denote by $G_0(f)$ the
			graph with vertices $1,\ldots,r$ in which $i\ne j$ are joined by
			an edge if $X^i\cap X^j\cap\Red(X_0)\ne\varnothing$ as germs at
			$x$.

			Suppose $G_0(f)$ is connected. Then there exists a sufficiently small representative $f:X\to T$ such that $X_t$ is connected for each $t\in T$.
		\end{theorem}

	\begin{proof}
	\emph{Step 1: Connected fibers of the components on a common representative.} Each
	$X^i$ is irreducible of dimension $k+q$, and by
	\Cref{lem:component-openness} its fibers are of pure dimension $q$. By
	hypothesis its special fiber $(X^i)_0$ is generically reduced along each
	of its irreducible components. Thus
	\Cref{thm:analytic-higher-irreducible} applies to $f|_{X^i}$.

	To get a common representative choose a relative embedding and general
	linear forms $L_1,\ldots,L_q$ such that
	$\Phi:=(f,L_1,\ldots,L_q):(X,x)\to(Y,0)\times(\mathbb C^q,0)$ is finite.
	Impose simultaneously the finitely many open conditions on the sections
	that are required in the proof of \Cref{thm:analytic-higher-irreducible}
	for all $X^i$. Choose a finite representative $\Phi:X\to T\times P$,
	where $P\subset\mathbb C^q$ is a polydisc and $T$ is an irreducible
	representative of $(Y,0)$. The image of each $X^i$ is a closed analytic
	subset of dimension $k+q$ of the irreducible space $T\times P$. So it is
	equal to $T\times P$. In particular, each fiber $(X^i)_t$ is nonempty.
	Represent the normalizations used in
	\Cref{thm:analytic-higher-irreducible} by the full preimages of the
	corresponding components and sections. Then by that theorem, after $T$
	is replaced by a smaller representative, each $(X^i)_t$ is connected on
	these fixed finite representatives.

	\emph{Step 2: Intersections across each partition.} Let $\{1,\ldots,r\}=A\amalg B$ be a partition into two nonempty sets. Set $X_A:=\bigcup_{i\in A}X^i$ and $X_B:=\bigcup_{j\in B}X^j$. Because $G_0(f)$ is connected, it has an edge that joins some $i\in A$ and $j\in B$. By the definition of $G_0(f)$ there are points of $X^i\cap X^j\cap\Red(X_0)$ arbitrarily close to $x$. So we can choose a point
	\[
	        y_{A,B}\in X^i\cap X^j\cap\Red(X_0)
	        \subseteq X_A\cap X_B\cap\Red(X_0)
	\]
	in the interior of the representative from Step~1. Choose a neighborhood $U_{A,B}$ of $y_{A,B}$ contained in this representative. Applying Lemma~\ref{lem:partition-persistence} to the decomposition $X=X_A\cup X_B$ of the whole family at $y_{A,B}$ we get a neighborhood $V_{A,B}$ of $0$ in $Y$ such that
	\[
	        (X_A)_t\cap(X_B)_t\cap U_{A,B}\ne\varnothing
	        \qquad(t\in V_{A,B}).
	\]
	Note that in each application of the lemma the special fiber is the
	original $X_0$. Because there are finitely many partitions, we can
	replace $T$ by a smaller representative contained in the intersection of
	all the $V_{A,B}$.

	\emph{Step 3: Conclusion.} Let $t\in T$. Suppose $X_t=E\amalg F$ is a
	separation of $X_t$ into two nonempty open and closed subsets. By Step~1
	each fiber $(X^i)_t$ is nonempty and connected. So it is contained in
	either $E$ or $F$. Because these fibers cover $X_t$, we get a partition
	$\{1,\ldots,r\}=A\amalg B$ into two nonempty sets such that
	$(X_A)_t\subseteq E$ and $(X_B)_t\subseteq F$. Then
	$(X_A)_t\cap(X_B)_t=\varnothing$, which contradicts Step~2. Hence $X_t$
	is connected for each $t\in T$.
	\end{proof}
\begin{example}[A pairwise intersection that disappears]\label{ex:disappearing-pairwise-intersection}
Let $(a,b,c,s,t)$ be coordinates on $(\mathbb C^5,0)$. Set $f:=(s,t)$ and
	\[
	        X^1:=V(a,b),\qquad X^2:=V(c,b-t),\qquad
	        X^3:=V(a,c),\qquad X:=X^1\cup X^2\cup X^3.
	\]
	The ideal of $X$ is $I_X=(ac,a(b-t),bc)$.
	Each $X^i$ is a smooth germ of dimension three whose fibers are reduced
	lines. The local ring of the special fiber of the whole family is
 $\cO_{X_0,0}=\mathbb C\{a,b,c\}/(ab,ac,bc)$. So $X_0$ is the reduced union of the three coordinate axes. Thus $G_0(f)$ is a complete graph. But
	\[
	        X^1\cap X^2=V(a,b,c,t) \ \ \text{and} \ \
	        f(X^1\cap X^2)\subseteq\{t=0\}.
	\]
	So $(X^1)_{(s,t)}\cap(X^2)_{(s,t)}=\varnothing$ for $t\ne0$. The fibers of
	$X$ remain connected because of the third component. Indeed,
	$(X^3)_{(s,t)}$ meets $(X^1)_{(s,t)}$ at $(a,b,c)=(0,0,0)$, and it meets
	$(X^2)_{(s,t)}$ at $(a,b,c)=(0,t,0)$. Taking the product of the source
	with an additional coordinate on which $f$ does not depend we get the
	same phenomenon with reduced points of intersection which are different
	from the distinguished point and arbitrarily close to it.

	Consider the union $W:=X^1\cup X^2$. The ideals of $X^1$ and $X^2$ are generated by disjoint pairs of independent linear coordinates. So
	       $ I_W=(a,b)(c,b-t)$, and thus
	        $\cO_{W_0,0}=\mathbb C\{a,b,c\}/(ac,ab,bc,b^2).$
	The class of $b$ in this ring is nonzero, and it is annihilated by $(a,b,c)$. Hence $W_0$ is not reduced although $X_0$ is reduced. Pulling back $W$ along the curve $\Gamma:=\{t=0\}$ in the base we get
	\[
	        \cO_{W\times_Y\Gamma,0}
	        =\mathbb C\{a,b,c,s\}/(ac,ab,bc,b^2).
	\]
	The class of $b$ vanishes in the reduction of this ring. So the special
	fiber over $s=0$ of the reduction is $\mathbb C\{a,c\}/(ac)$, which is
	different from $\cO_{W_0,0}$. This explains the assumption $W=X$ in
	Lemma~\ref{lem:reduced-curve-basechange}\ref{curve-bc-b}. In the proof of
	Theorem~\ref{thm:CM-version} the component $X^3$ lies on one side of each
	partition. So there we always use the special fiber of the whole family,
	which is reduced.
	\end{example}

	\raggedbottom

\end{document}